\documentclass[preprint,12pt,nopreprintline]{elsarticle}

\usepackage{amsmath,amssymb,amsfonts}
\usepackage{amsthm}
\usepackage{mathrsfs}
\usepackage{graphicx}
\usepackage{xcolor}
\usepackage{textcomp}
\usepackage{tikz}
\usetikzlibrary{positioning,calc,svg.path}
\usepackage[colorlinks=true,allcolors=blue]{hyperref}

\definecolor{ORCIDiconcol}{HTML}{A6CE39}
\tikzset{
  ORCIDiconpic/.pic={
    \fill[ORCIDiconcol] svg{M256,128c0,70.7-57.3,128-128,128C57.3,256,0,198.7,0,128C0,57.3,57.3,0,128,0C198.7,0,256,57.3,256,128z};
    \fill[white] svg{M86.3,186.2H70.9V79.1h15.4v48.4V186.2z}
                 svg{M108.9,79.1h41.6c39.6,0,57,28.3,57,53.6c0,27.5-21.5,53.6-56.8,53.6h-41.8V79.1z M124.3,172.4h24.5c34.9,0,42.9-26.5,42.9-39.7c0-21.5-13.7-39.7-43.7-39.7h-23.7V172.4z}
                 svg{M88.7,56.8c0,5.5-4.5,10.1-10.1,10.1c-5.6,0-10.1-4.6-10.1-10.1c0-5.6,4.5-10.1,10.1-10.1C84.2,46.7,88.7,51.3,88.7,56.8z};
  }
}
\makeatletter
\newlength{\ORCID@xh}
\DeclareRobustCommand\ORCIDicon[1]{%
\texorpdfstring{%
\setlength{\ORCID@xh}{\fontcharht\font`X}%
\href{https://orcid.org/#1}{\mbox{%
\begin{tikzpicture}[yscale=-0.00390625*\ORCID@xh,xscale=0.00390625*\ORCID@xh,transform shape]
\pic{ORCIDiconpic};
\end{tikzpicture}}}}{}}
\makeatother

\theoremstyle{plain}
\newtheorem{theorem}{Theorem}
\newtheorem{lemma}[theorem]{Lemma}
\newtheorem{proposition}[theorem]{Proposition}
\newtheorem{corollary}[theorem]{Corollary}
\theoremstyle{definition}
\newtheorem{definition}[theorem]{Definition}
\theoremstyle{remark}
\newtheorem{remark}[theorem]{Remark}

\begin{document}

\begin{frontmatter}

\title{Extension, kernels and factorization of $2$-quasitraces on real C$^*$-algebras}

\author[a,b]{Abdugafur A. Rakhimov\,\ORCIDicon{0000-0002-2675-1510}}
\ead{rakhimov@ktu.edu.tr}

\author[c]{Nilufarkhon V. Rakhmonova\,\ORCIDicon{0009-0005-5393-0046}\corref{cor1}}
\ead{rahmonovanilufar406@gmail.com}
\cortext[cor1]{Corresponding author.}

\affiliation[a]{organization={Department of Algebra and Functional Analysis, National University of Uzbekistan named after M.~Ulugbek},
            city={Tashkent},
            country={Uzbekistan}}

\affiliation[b]{organization={Department of Mathematics, Faculty of Science, Karadeniz Technical University},
            city={Trabzon},
            country={Turkey}}

\affiliation[c]{organization={Department of Digital Technologies and Mathematics, Kokand University},
            city={Kokand},
            country={Uzbekistan}}

\begin{abstract}
Quasitraces play a significant role in the study of structural properties of C$^*$-algebras,
especially in connection with finiteness and classification problems. We study quasitraces on real
C$^*$-algebras, where the passage to the complexification is obstructed: a $2$-quasitrace on a real
C$^*$-algebra extends canonically only to a quasitrace on its complexification, and the
complexification of a real AW$^*$-algebra need not be an AW$^*$-algebra. Working intrinsically in the
real algebra, we show that every quasitrace on a unital real C$^*$-algebra is order-preserving and
Lipschitz continuous, by an argument which avoids $2\times2$ matrices and rank functions and applies
verbatim in the complex case, and we establish a real analogue of the Blackadar--Handelman
correspondence between quasitraces and lower semicontinuous rank functions. For $2$-quasitraces we
describe the kernel and the induced quasitrace on the quotient, prove that a real C$^*$-algebra whose
closed unit ball is complete with respect to the metric of a faithful $2$-quasitrace is a finite real
AW$^*$-algebra, and show that every $2$-quasitrace factors through a finite real AW$^*$-algebra; it
factors through one with an AW$^*$-complexification if and only if it extends to a $2$-quasitrace on
the complexification. Combined with recent results of J.~Arulseelan (2026, preprint), this implies
that every $2$-quasitrace on a unital real C$^*$-algebra extends to its complexification, is an
$n$-quasitrace for every $n$, and is a trace whenever the complexification is exact.
\end{abstract}


\end{frontmatter}

\section{Introduction}\label{sec:intro}

Traces play an important role in the structure theory of C$^*$-algebras and of von Neumann
algebras; for example, every II$_1$ factor admits a unique tracial state. Not every C$^*$-algebra
possesses a trace, however. In 1982 B.~Blackadar and D.~Handelman \cite{bib1} introduced a generalization of traces,
called quasitraces. Although this notion does not completely replace a trace, they and other
researchers obtained analogues of many results available for traces \cite{bib1,bib3,bib8}. It was a
long-standing open problem (Kaplansky) whether every $2$-quasitrace on a C$^*$-algebra is a trace;
U.~Haagerup \cite{bib8} proved this for exact C$^*$-algebras, and the problem is equivalent to the question
whether every AW$^*$-factor of type $II_1$ is a von Neumann algebra \cite{bib1,bib11} (see \cite{bib19} for
further equivalent formulations). A counterexample has recently been announced in \cite{bib20}; at the time
of writing it has not appeared in a refereed journal, and our results do not depend on it.

In this paper we study quasitraces on real C$^*$-algebras. A real C$^*$-algebra $R$ is contained in
its complexification $A=R+iR$, and a natural approach is to transfer the complex results from $A$
to $R$. This approach meets two obstacles. First, the correspondence between quasitraces on $R$ and
on $A$ is not known to be bijective: a $2$-quasitrace on $R$ extends in a canonical way only to a
quasitrace on $A$ (Lemma~\ref{lemext}), and there are quasitraces on complex C$^*$-algebras which are
not $2$-quasitraces (Kirchberg, see \cite{bib11}). Second, the complexification of a real AW$^*$-algebra
need not be an AW$^*$-algebra. Therefore most of our proofs are carried out directly in the real
algebra; the passage to $A$ is used as a second proof whenever it is available.

Our results fall into three groups. (i) \emph{Arbitrary quasitraces.} Every ($1$-)quasitrace on a
unital real C$^*$-algebra is order-preserving and Lipschitz continuous (Theorem~\ref{thmmon}), with an
intrinsic proof which does not use $2\times2$ matrices, and quasitraces correspond bijectively to lower
semicontinuous weakly subadditive rank functions (Theorem~\ref{thmrank}). (ii) \emph{Intrinsic results for
$2$-quasitraces.} The kernel of a $2$-quasitrace is a closed ideal and the quasitrace passes to a faithful
quasitrace on the quotient (Theorem~\ref{thmker}); a real C$^*$-algebra whose closed unit ball is complete with
respect to the metric of a faithful $2$-quasitrace is a finite real AW$^*$-algebra (Theorem~\ref{thmcompl});
every $2$-quasitrace factors through a finite real AW$^*$-algebra (Theorem~\ref{thmfact}(a)). (iii)
\emph{Results involving the complexification.} Center-valued quasitraces on $R$ and on $A$ are compared
(Section~\ref{sec:cv}); the $2$-quasitraces which factor through a finite real AW$^*$-algebra with an
AW$^*$-complexification are exactly the extendable ones (Theorem~\ref{thmfact}(b)); and we deduce a partial
real analogue of Haagerup's theorem for exact algebras (Corollary~\ref{corexact}). Finally, combining
Theorem~\ref{thmfact}(a) with recent results of J.~Arulseelan \cite{bib13} on finite real AW$^*$-algebras, we show
that every $2$-quasitrace on a unital real C$^*$-algebra is extendable (Theorem~\ref{thmallext}); consequently
it is an $n$-quasitrace for every $n$, and it is a trace if $R+iR$ is exact (Corollary~\ref{corallext}).

The present paper continues \cite{bib15}, where the center-valued quasitrace of a finite real AW$^*$-algebra
with an AW$^*$-complexification, the real Blackadar--Handelman correspondence and a first version of the
kernel theorem were announced, mostly without proofs. Compared with \cite{bib15}, the following is new here:
the intrinsic proof of monotonicity (Theorem~\ref{thmmon}) for $1$-quasitraces, the parametrized
Lemma~\ref{lemBH}, the completeness theorem (Theorem~\ref{thmcompl}), the factorization theorem
(Theorem~\ref{thmfact}) and Proposition~\ref{prop2n}, and all of Section~\ref{sec:A}. A real analogue of
Haagerup's theorem for exact algebras was also stated in \cite{bib18}; see Remark~\ref{remRR} for the relation
to our Corollary~\ref{corexact}. 

\section{Preliminaries}\label{sec:prelim}

A W$^*$-algebra is a weakly closed $*$-subalgebra of the algebra $B(H)$ of all bounded linear
operators on a complex Hilbert space $H$, containing the identity operator \cite{bib4}. A real W$^*$-algebra
is a weakly closed real $*$-subalgebra $R\subseteq B(H)$ containing the identity operator and
satisfying $R\cap iR=\{0\}$ \cite{bib10}. A C$^*$-algebra is a Banach $*$-algebra over $\mathbb C$ whose
norm satisfies $\|a^*a\|=\|a\|^2$ for all $a$. A real C$^*$-algebra is a Banach $*$-algebra $R$ over
$\mathbb R$ such that $\|x^*x\|=\|x\|^2$ and $1+x^*x$ is invertible for every $x\in R$ \cite{bib10,bibGoodearl,bibLi}. Its
complexification $A=R+iR$ is a C$^*$-algebra whose norm extends the norm of $R$ \cite{bib10}. Baer
$*$-rings are $*$-rings in which the right annihilator of any non-empty subset is a principal right
ideal generated by a projection. (Real) C$^*$-algebras which are Baer $*$-rings are called (real)
AW$^*$-algebras \cite{bib5}. Every W$^*$-algebra is an AW$^*$-algebra, but not every AW$^*$-algebra is a
W$^*$-algebra. Factors are classified into types $I_n$, $I_\infty$, $II_1$, $II_\infty$ and $III$
(see, e.g., \cite{bib2}); analogous notions for AW$^*$-algebras can be found in \cite{bib5}. For every element $x$
of an AW$^*$-algebra, the right and left support projections $\mathrm{RP}(x)$, $\mathrm{LP}(x)$ exist;
for a self-adjoint $a$ and $\lambda\in\mathbb R$ we write
$E_{(\lambda,\infty)}(a)=\mathrm{RP}\big((a-\lambda1)_+\big)$ \cite[Remark~1.5]{bib3}.

For a (real or complex) C$^*$-algebra $B$ we write $B_h=\{a\in B:a^*=a\}$, $B_+$ for the set of
positive elements, and, if $B$ is real, $B_k=\{b\in B:b^*=-b\}$. Every $x$ in a real C$^*$-algebra
$R$ is uniquely written as $x=a+b$ with $a=\frac{x+x^*}2\in R_h$, $b=\frac{x-x^*}2\in R_k$. For
$x_1,\dots,x_k\in R$ we denote by $C^*(x_1,\dots,x_k)$ the closed real $*$-subalgebra generated by
them. The center of $R$ is $Z(R)=\{a\in R: ab=ba \text{ for all } b\in R\}$, and
$Z(R)_h=Z(R)\cap R_h$, $Z(R)_k=Z(R)\cap R_k$. We write $e_{ij}$ for the matrix units, and
$M_n(R)=R\otimes M_n(\mathbb R)$.

\begin{definition}\label{defq}
{\rm \cite{bib1}} Let $A$ be a unital C$^*$-algebra. A \emph{quasitrace} ($1$-quasitrace) on $A$ is a
function $\tau\colon A\to\mathbb C$ such that
\begin{itemize}
\item[(i)] $\tau(x^*x)=\tau(xx^*)\ge0$ for $x\in A$;
\item[(ii)] $\tau(a+ib)=\tau(a)+i\tau(b)$ for $a,b\in A_h$;
\item[(iii)] $\tau$ is linear on every commutative C$^*$-subalgebra of $A$.
\end{itemize}
A quasitrace $\tau$ is called an \emph{$n$-quasitrace} $(n\ge2)$ if there is a quasitrace $\tau_n$ on
$M_n(A)$ with $\tau_n(x\otimes e_{11})=\tau(x)$, $x\in A$; it is \emph{faithful} if $\tau(x^*x)=0$
implies $x=0$, and \emph{normalized} if $\tau(1)=1$. A linear quasitrace is called a \emph{trace}.
\end{definition}

\begin{definition}\label{defrq}
{\rm \cite[Definition~3.2]{bib7}, \cite[Definition~2]{bib15}} Let $R$ be a unital real C$^*$-algebra. A \emph{quasitrace} on $R$ is a function
$\tau\colon R\to\mathbb R$ such that
\begin{itemize}
\item[(i$'$)] $\tau(x^*x)=\tau(xx^*)\ge0$ for $x\in R$;
\item[(ii$'$)] $\tau(a+b)=\tau(a)$ for $a\in R_h$, $b\in R_k$;
\item[(iii$'$)] $\tau$ is linear on every commutative real C$^*$-subalgebra of $R$.
\end{itemize}
$n$-quasitraces, faithful and normalized quasitraces and traces on $R$ are defined as in
Definition~\ref{defq}.
\end{definition}

Throughout the paper, a commutative real C$^*$-subalgebra of $R$ means a norm closed commutative real
$*$-subalgebra of $R$; in particular, it contains $x^*$ together with $x$.

We shall often use the following involution of $A=R+iR$. The facts collected in Lemmas~\ref{lemalpha}
and \ref{lemsup} are well known (see \cite{bib10,bib17}).

\begin{lemma}\label{lemalpha}
{\rm (cf. \cite{bib10,bib17})} Let $R$ be a unital real C$^*$-algebra, $A=R+iR$ its complexification, and let
$\alpha(x+iy)=x^*+iy^*$ $(x,y\in R)$. Then $\alpha$ is a complex-linear involutive
$*$-anti-automorphism of $A$, and:
\begin{itemize}
\item[(a)] $R=\{z\in A:\ \alpha(z)=z^*\}$ and $R_h=\{a\in A_h:\ \alpha(a)=a\}$;
\item[(b)] $\alpha(A_+)=A_+$ and $\alpha(Z(A))=Z(A)$;
\item[(c)] if $B_c$ is a commutative C$^*$-subalgebra of $A$ with $\alpha(B_c)=B_c$, then $B_c=B+iB$,
where $B=B_c\cap R$ is a commutative real C$^*$-subalgebra of $R$.
\end{itemize}
\end{lemma}

\begin{proof}[Proof of {\rm(c)}]
If $z=x+iy\in B_c$ $(x,y\in R)$, then $\alpha(z)^*=x-iy\in B_c$, so $x=\frac12\big(z+\alpha(z)^*\big)$ and
$y=\frac1{2i}\big(z-\alpha(z)^*\big)$ belong to $B=B_c\cap R$. Clearly $B$ is a norm closed commutative
real $*$-subalgebra of $R$.
\end{proof}

\begin{lemma}\label{lemsup} Let $R$ be a unital real C$^*$-algebra such that $A=R+iR$ is an AW$^*$-algebra. Then $\alpha$
restricts to an order automorphism of the projection lattice $P(A)$. If $(p_i)$ is a family of
projections of $R$ and $q$ is its supremum in $A$, then $q$ belongs to $R$, i.e. $q$ is the supremum of $(p_i)$
in $R$.
\end{lemma}
\begin{proof}
If $p\in P(A)$, then $\alpha(p)^*=\alpha(p^*)=\alpha(p)$ and $\alpha(p)^2=\alpha(p^2)=\alpha(p)$. If
$p\le q$, i.e. $pq=p$, then $\alpha(q)\alpha(p)=\alpha(pq)=\alpha(p)$, i.e. $\alpha(p)\le\alpha(q)$.
Since $\alpha^2=\mathrm{id}$, $\alpha$ is an order automorphism of $P(A)$ and preserves suprema. Let
$(p_i)\subseteq P(R)$ and $q=\sup_Ap_i$. By Lemma~\ref{lemalpha}(a), $\alpha(p_i)=p_i$, hence
$\alpha(q)=\sup_A\alpha(p_i)=q$; as $q\in A_h$, Lemma~\ref{lemalpha}(a) gives $q\in R$. Every upper
bound of $(p_i)$ in $P(R)$ is an upper bound in $P(A)$, hence majorizes $q$; thus $q=\sup_Rp_i$.
\end{proof}

\begin{lemma}\label{lemform}
{\rm (cf. \cite[Proposition~4.3.1]{bib10})} Let $N$ be an AW$^*$-algebra, let $\beta$ be a complex-linear involutive $*$-anti-automorphism of $N$,
and put $M=\{z\in N:\ \beta(z)=z^*\}$. Then $M$ is a real AW$^*$-algebra with $N=M+iM$ and
$M\cap iM=\{0\}$. If $N$ is finite, then so is $M$.
\end{lemma}

\begin{remark}\label{remAW}
Several results below assume that the complexification $A=R+iR$ is an AW$^*$-algebra. This holds,
for instance, if $R$ is a real W$^*$-algebra (then $A$ is a W$^*$-algebra \cite{bib10}), if
$R=C_{\mathbb R}(X)$ with $X$ extremally disconnected (then $A=C(X)$), and, by Lemma~\ref{lemform}, if
$R=\{z\in N:\beta(z)=z^*\}$ for an AW$^*$-algebra $N$ and a complex-linear involutive
$*$-anti-automorphism $\beta$ of $N$ (e.g. $R=M_n(\mathbb R)\subseteq M_n(\mathbb C)$ with
$\beta(z)=z^{t}$). It fails in general.
In \cite[Example 5 from \S 4.2]{bib10}, an example of a commutative real AW$^*$-algebra $B$ is constructed whose complexification $B+iB$ is not a (complex) AW$^*$-algebra.
By \cite[Theorems~7.4 and 7.16]{bib13}, the obstruction is concentrated in the largest central
summand $zR$ in which every projection is central: the complexification of $(1-z)R$ is always an
AW$^*$-algebra.
\end{remark}
The next lemma collects elementary facts which are used throughout the paper; in the complex case they
are standard (cf. \cite{bib1}).

\begin{lemma}\label{lembasic}
Let $\tau$ be a quasitrace on a unital real C$^*$-algebra $R$.
\begin{itemize}
\item[(a)] Let $C$ be the closed real subalgebra of $R$ generated by $1$ and finitely many pairwise
commuting elements $c_1,\dots,c_k\in R_h$. Then $C\cong C_{\mathbb R}(X)$ for a compact Hausdorff
space $X$ ($c\mapsto\hat c$), and there is a positive Radon measure $\mu_C$ on $X$ with
\begin{equation}\label{eqmeas}
\tau(c)=\int_X\hat c\,d\mu_C\quad (c\in C),\qquad \mu_C(X)=\tau(1).
\end{equation}
In particular, $|\tau(a)|\le\tau(1)\|a\|$ and $\tau(a+s1)=\tau(a)+s\tau(1)$ for $a\in R_h$,
$s\in\mathbb R$.
\item[(b)] $\tau(uau^*)=\tau(a)$ for every $a\in R_h$ and every unitary $u\in R$.
\item[(c)] $x\,g(x^*x)\,x^*=(tg)(xx^*)$ for every $x\in R$ and every continuous function $g$ on
$[0,\infty)$.
\item[(d)] $\tau(c)=\tau(c^*)$ for all $c\in R$; if $\tau$ is linear, then $\tau(xy)=\tau(yx)$ for
all $x,y\in R$.
\end{itemize}
\end{lemma}

\begin{proof}
(a) $C$ is commutative and consists of self-adjoint elements, hence $C\cong C_{\mathbb R}(X)$. By
(iii$'$), $\tau$ is linear on $C$, and it is positive: if $c\ge0$, then $c^{1/2}\in C$ and
$\tau(c)=\tau((c^{1/2})^*c^{1/2})\ge0$. The Riesz representation theorem gives $\mu_C$. The last
assertions follow from \eqref{eqmeas} with $C=C^*(a,1)$.

(b) If $a\ge0$, put $y=a^{1/2}u^*$; then $y^*y=ua u^*$, $yy^*=a$, and (i$'$) gives
$\tau(uau^*)=\tau(a)$. For $a\in R_h$ apply this to $a+s1\ge0$, $s=\|a\|$, and use (a).

(c) This is clear for $g(t)=t^n$, hence for polynomials, and follows by approximation.

(d) By (ii$'$), $\tau(c)=\tau\big(\frac{c+c^*}2\big)=\tau(c^*)$. If $\tau$ is linear, polarization of
$\tau(x^*x)=\tau(xx^*)$ gives $\tau(x^*y+y^*x)=\tau(xy^*+yx^*)$; by the first assertion
$\tau(x^*y)=\tau(y^*x)$ and $\tau(xy^*)=\tau(yx^*)$, hence $\tau(x^*y)=\tau(yx^*)$, i.e.
$\tau(uv)=\tau(vu)$ with $u=x^*$, $v=y$.
\end{proof}

The following construction relates $2$-quasitraces on $R$ to quasitraces on $A$.

\begin{lemma}\label{lemext}
Let $\tau$ be a $2$-quasitrace on a unital real C$^*$-algebra $R$ with extension $\tau_2$ to
$M_2(R)$, let $A=R+iR$ and
\[
\varphi\colon A\to M_2(R),\qquad \varphi(x+iy)=\begin{pmatrix} x&-y\\ y&x\end{pmatrix}\qquad (x,y\in R).
\]
Then $\varphi$ is an injective unital $*$-homomorphism of real $*$-algebras, and
\[
\tilde\tau(h+ik)=\tfrac12\,\tau_2(\varphi(h))+\tfrac{i}{2}\,\tau_2(\varphi(k))\qquad (h,k\in A_h)
\]
is a quasitrace on $A$ such that $\tilde\tau|_R=\tau$ and $\tilde\tau\circ\alpha=\tilde\tau$.
The quasitrace $\tilde\tau$ may depend on the choice of the extension $\tau_2$; cf.\
Lemma~\ref{lemextend}(a), where this dependence is removed by symmetrization.
\end{lemma}

\begin{proof}
The embedding $\varphi$ is standard (cf. \cite[Proposition~7.3]{bib13}); that it is a $*$-homomorphism is a direct
computation; in particular $\varphi(A_h)\subseteq
M_2(R)_h$, so $\tilde\tau$ is well defined, real on $A_h$, and (ii) holds by construction.

(i) For $z\in A$ we have
$\tilde\tau(z^*z)=\frac12\tau_2(\varphi(z)^*\varphi(z))=\frac12\tau_2(\varphi(z)\varphi(z)^*)=\tilde\tau(zz^*)\ge0$.

(iii) If $B\subseteq A$ is a commutative C$^*$-subalgebra, the elements $\varphi(h)$, $h\in B_h$,
are pairwise commuting self-adjoint elements of $M_2(R)$, so $\tau_2$ is linear on the real
C$^*$-algebra generated by them; hence $\tilde\tau$ is real linear on $B_h$, and by (ii) complex
linear on $B=B_h+iB_h$.

For $a\in R_h$ we have $\varphi(a)=a\otimes e_{11}+a\otimes e_{22}$, the summands commute, and
$U(a\otimes e_{11})U^*=a\otimes e_{22}$ for the unitary $U=1\otimes(e_{12}+e_{21})$; by
Lemma~\ref{lembasic}(b) for $\tau_2$, $\tilde\tau(a)=\frac12\big(\tau(a)+\tau(a)\big)=\tau(a)$.

For $z=x+iy$ we have $\varphi(\alpha(z))=\begin{pmatrix}x^*&-y^*\\ y^*&x^*\end{pmatrix}
=V\varphi(z)^*V^*$ with $V=1\otimes(e_{11}-e_{22})$. If $h\in A_h$, then $\varphi(h)^*=\varphi(h)$,
and Lemma~\ref{lembasic}(b) gives $\tau_2(\varphi(\alpha(h)))=\tau_2(\varphi(h))$. Since $\alpha$ is
complex linear and $\alpha(A_h)=A_h$, we get $\tilde\tau\circ\alpha=\tilde\tau$. Finally, let
$b\in R_k$. Then $-ib\in A_h$ and $\alpha(-ib)=-ib^*=ib$, so
$\tilde\tau(-ib)=\tilde\tau(ib)=-\tilde\tau(-ib)$ (linearity on $C^*(ib,1)$), i.e.
$\tilde\tau(-ib)=0$, and $\tilde\tau(b)=i\tilde\tau(-ib)=0=\tau(b)$. Together with (ii$'$) this gives
$\tilde\tau|_R=\tau$.
\end{proof}

Restricting quasitraces from $A$ to $R$ is unproblematic.

\begin{proposition}\label{proprestr}
Let $R$ be a unital real C$^*$-algebra and $\sigma$ a quasitrace on $A=R+iR$. Then
$\tau(a+b)=\sigma(a)$ $(a\in R_h,\ b\in R_k)$ is a quasitrace on $R$. If $\sigma$ is an
$n$-quasitrace, then so is $\tau$.
\end{proposition}

\begin{proof}
For $a\in R_h\subseteq A_h$ the number $\sigma(a)$ is real, so $\tau$ is real valued, and (ii$'$)
holds by definition.

(i$'$) Let $x\in R$. Then $x^*x,xx^*\in R_h$, hence $\tau(x^*x)=\sigma(x^*x)=\sigma(xx^*)=\tau(xx^*)\ge0$.

(iii$'$) Let $B\subseteq R$ be a commutative real C$^*$-subalgebra, $x=a+b$, $y=c+d\in B$ with
$a,c\in R_h$, $b,d\in R_k$, and $\lambda\in\mathbb R$. Since $B$ is self-adjoint,
$a=\frac{x+x^*}2$ and $c=\frac{y+y^*}2$ belong to $B$, and $B+iB$ is a commutative C$^*$-subalgebra of
$A$, on which $\sigma$ is linear. Hence
$\tau(\lambda x+y)=\sigma(\lambda a+c)=\lambda\sigma(a)+\sigma(c)=\lambda\tau(x)+\tau(y)$.

Now let $\sigma_n$ be a quasitrace on $M_n(A)$ with $\sigma_n(z\otimes e_{11})=\sigma(z)$. Since
$M_n(A)=M_n(R)+iM_n(R)$ is the complexification of $M_n(R)$, the first part shows that
$\tau_n(H+K)=\sigma_n(H)$ $(H\in M_n(R)_h,\ K\in M_n(R)_k)$ is a quasitrace on $M_n(R)$. For $x=a+b$
with $a\in R_h$, $b\in R_k$, the elements $a\otimes e_{11}$ and $b\otimes e_{11}$ are self-adjoint and
skew-adjoint, respectively, so $\tau_n(x\otimes e_{11})=\sigma_n(a\otimes e_{11})=\sigma(a)=\tau(x)$.
\end{proof}

In \cite[Theorem~3.3]{bib7} (see also \cite[Theorem~7]{bib15}) the case $n=1$ of Proposition~\ref{proprestr} is proved in
the same way.

\begin{definition}\label{defextend}
A quasitrace $\tau$ on $R$ is called \emph{extendable} if there is a $2$-quasitrace $\sigma$ on
$A=R+iR$ such that $\sigma(a)=\tau(a)$ for all $a\in R_h$.
\end{definition}

\begin{lemma}\label{lemextend}
Let $R$ be a unital real C$^*$-algebra and $A=R+iR$.
\begin{itemize}
\item[(a)] If $\tau$ is extendable, then there is a $2$-quasitrace $\sigma$ on $A$ with
$\sigma\circ\alpha=\sigma$ and $\sigma|_R=\tau$; moreover, $\tau$ is a $2$-quasitrace.
\item[(b)] Every $4$-quasitrace on $R$ is extendable.
\item[(c)] Every trace on $R$ is extendable.
\item[(d)] If $A$ is an AW$^*$-algebra, then every $2$-quasitrace on $R$ is extendable.
\end{itemize}
\end{lemma}

\begin{proof}
(a) Let $\sigma_0$ be a $2$-quasitrace on $A$ which coincides with $\tau$ on $R_h$, with extension
$(\sigma_0)_2$ to $M_2(A)$. Since $\alpha$ is a complex-linear $*$-anti-automorphism preserving
commutative C$^*$-subalgebras, $\sigma_0\circ\alpha$ is again a quasitrace, and
$\alpha_2([z_{ij}])=[\alpha(z_{ji})]$ is a $*$-anti-automorphism of $M_2(A)$ with
$\alpha_2(z\otimes e_{11})=\alpha(z)\otimes e_{11}$; hence $\sigma_0\circ\alpha$ is a
$2$-quasitrace with extension $(\sigma_0)_2\circ\alpha_2$. Conditions (i)--(iii) of
Definition~\ref{defq} are preserved under sums, so $\sigma=\frac12(\sigma_0+\sigma_0\circ\alpha)$ is a
$2$-quasitrace with extension $\sigma_2=\frac12\big((\sigma_0)_2+(\sigma_0)_2\circ\alpha_2\big)$,
$\sigma\circ\alpha=\sigma$ and $\sigma_2\circ\alpha_2=\sigma_2$. For $a\in R_h$ we have
$\alpha(a)=a$, hence $\sigma(a)=\tau(a)$. If $b\in R_k$, then, as at the end of the proof of
Lemma~\ref{lemext}, $\alpha(-ib)=ib$ gives $\sigma(b)=0=\tau(b)$; thus $\sigma|_R=\tau$. Since
$\sigma$ is a $2$-quasitrace on $A$ which coincides with $\tau$ on $R_h$, Proposition~\ref{proprestr}
shows that $\tau$ is a $2$-quasitrace.

(b) Let $\tau_4$ be a quasitrace on $M_4(R)=M_2(M_2(R))$ with $\tau_4(x\otimes e_{11})=\tau(x)$, and put
$\rho(X)=\tau_4(X\otimes e_{11})$ $(X\in M_2(R))$. Then $\rho$ is a quasitrace on $M_2(R)$ with
$\rho(x\otimes e_{11})=\tau(x)$, and $\tau_4$ is an extension of $\rho$ to $M_2(M_2(R))$. Let $\sigma$ be
the quasitrace of Lemma~\ref{lemext} built from $\tau_2=\rho$. Note that $M_2(A)=M_2(R)+iM_2(R)$ is the
complexification of $M_2(R)$. Applying Lemma~\ref{lemext} to the $2$-quasitrace $\rho$ on $M_2(R)$ we
obtain the quasitrace
\begin{gather*}
\sigma'(H+iK)=\tfrac12\tau_4\big(\varphi_2(H)\big)+\tfrac i2\tau_4\big(\varphi_2(K)\big),\\
\varphi_2(X+iY)=\begin{pmatrix}X&-Y\\ Y&X\end{pmatrix}\quad(X,Y\in M_2(R)),
\end{gather*}
on $M_2(A)$. If $z=x+iy\in A_h$, then $\varphi_2(z\otimes e_{11})$ and $\varphi(z)\otimes e_{11}$ are
elements of $M_2(M_2(R))=M_4(R)$ with the same entries $x,-y,y,x$ in different positions; they are
conjugate by a permutation unitary of $M_4(R)$, so Lemma~\ref{lembasic}(b) gives
$\sigma'(z\otimes e_{11})=\frac12\tau_4(\varphi(z)\otimes e_{11})=\frac12\rho(\varphi(z))=\sigma(z)$.
By complex linearity this holds for all $z\in A$. Thus $\sigma$ is a $2$-quasitrace on $A$, and
$\sigma|_R=\tau$ by Lemma~\ref{lemext}.

(c) Let $\tau$ be a trace, and put $\sigma(x+iy)=\tau(x)+i\tau(y)$ $(x,y\in R)$. Then $\sigma$ is
complex linear, and for $z=c+id$ we have $z^*z=(c^*c+d^*d)+i(c^*d-d^*c)$,
$zz^*=(cc^*+dd^*)+i(dc^*-cd^*)$ with $c^*d-d^*c,\ dc^*-cd^*\in R_k$; by (ii$'$) and
Lemma~\ref{lembasic}(d), $\sigma(z^*z)=\tau(c^*c+d^*d)=\tau(cc^*+dd^*)=\sigma(zz^*)\ge0$. Hence $\sigma$
is a trace on $A$, and so is $\sigma\otimes\mathrm{Tr}$ on $M_2(A)$; thus $\sigma$ is a
$2$-quasitrace extending $\tau$. (This argument is standard; cf., e.g., the proof of \cite[Theorem~7.8]{bib13}.)

(d) The quasitrace $\tilde\tau$ of Lemma~\ref{lemext} is a quasitrace on the AW$^*$-algebra $A$,
hence a $2$-quasitrace by \cite[Corollary~II.1.10]{bib1}.
\end{proof}

\section{Center-valued quasitraces}\label{sec:cv}

\begin{definition}\label{defcv}
{\rm \cite{bib6}, \cite[Definition~3]{bib15}} Let $R$ be a unital real C$^*$-algebra. A \emph{center-valued quasitrace} on $R$ is a map
$T\colon R\to Z(R)$ such that
\begin{itemize}
\item[(a)] $T(x^*x)=T(xx^*)\ge0$ for $x\in R$;
\item[(b)] $T(a+b)=T(a)$ for $a\in R_h$ and $b\in R_k$;
\item[(c)] $T$ is linear on commutative real C$^*$-subalgebras of $R$.
\item[(d)] $T(x^*)=T(x)^*$ for any $x\in R$.
\end{itemize}
For a unital C$^*$-algebra $A$, a center-valued quasitrace $T\colon A\to Z(A)$ is defined by (a), (c)
and (b$'$) $T(a+ib)=T(a)+iT(b)$ for $a,b\in A_h$ (cf. \cite{bib3}).
\end{definition}

The following theorem is a real analogue of \cite[Theorem~1.27]{bib3}. It is proved in \cite{bib6} under the
additional assumption that $R+iR$ is an AW$^*$-algebra (by passing to the center-valued quasitrace of
$R+iR$); in \cite[Theorem~7.28]{bib13} it is proved for arbitrary finite real AW$^*$-algebras, with a
$Z(R)_h$-valued map $T_R$ which, by Remark~\ref{remT}(i), is the same object as $T$ below.

\begin{theorem}\label{thmT}
{\rm \cite[Theorem~4]{bib6}, \cite[Theorem~1]{bib15} (if $R+iR$ is an AW$^*$-algebra); \cite[Theorem~7.28]{bib13} (in general)}
Let $R$ be a finite real AW$^*$-algebra. Then there exists a unique center-valued
quasitrace $T\colon R\to Z(R)$ with the following properties:
\begin{enumerate}
\item $T(x^*x)=0$ if and only if $x=0$;
\item $T|_{P(R)}=D$, where $D$ is the center-valued dimension function of $R$ \cite[Theorem~3]{bib6};
\item $T(hx)=hT(x)$ for all $h\in Z(R)_h$ and $x\in R$;
\item $T(z)=z$ for all $z\in Z(R)_h$;
\item $T$ is order-preserving on $R_h$;
\item $\|T(x)-T(y)\|\le\|x-y\|$ for all $x,y\in R$.
\end{enumerate}
\end{theorem}

\begin{remark}\label{remT}
(i) For $a\in R_h$, $T$ is linear and positive on $C^*(a,1)$, so $T(a)=T(a_+)-T(a_-)$ is self-adjoint; by
Definition~\ref{defcv}(b) the range of $T$ is therefore contained in $Z(R)_h$. By Definition~\ref{defcv}(b) and property~4, $T(z)=\frac{z+z^*}{2}$ for $z\in Z(R)$; in particular, $T(z)=z$ fails
for $z\in Z(R)_k$, $z\ne0$ (e.g. for $R=\mathbb C$ regarded as a real algebra). Thus $T$ coincides
with the $Z(R)_h$-valued map $T_R$ of \cite[Theorem~7.28]{bib13}. (ii) Let $x=a+b$,
$y=c+d$ with $a,c\in R_h$, $b,d\in R_k$. Then $T(x)-T(y)=T(a)-T(c)$, and
$c-\|a-c\|1\le a\le c+\|a-c\|1$ together with Definition~\ref{defcv}(c) and properties~4, 5 gives
$\|T(a)-T(c)\|\le\|a-c\|\le\|x-y\|$, since $a-c=\frac{(x-y)+(x-y)^*}{2}$. This is property~6.
\end{remark}

\begin{theorem}\label{thmrestr}
Let $R$ be a unital real C$^*$-algebra, $A=R+iR$, and let $T_A\colon A\to Z(A)$ be a
center-valued quasitrace such that $\alpha\circ T_A=T_A\circ\alpha$. Then the map
$T_R\colon R\to Z(R)$,
\begin{equation}\label{eqrestr}
T_R(a+b)=T_A(a)\qquad (a\in R_h,\ b\in R_k),
\end{equation}
is a center-valued quasitrace on $R$. If $A$ is a finite AW$^*$-algebra and $T_A$ is its
center-valued quasitrace from \cite[Theorem~1.27]{bib3}, then the condition
$\alpha\circ T_A=T_A\circ\alpha$ is satisfied automatically.
\end{theorem}

\begin{proof}
\emph{Step 0: $T_R$ maps $R$ into $Z(R)$.} Let $a\in R_h$. The restriction of $T_A$ to the
commutative C$^*$-subalgebra $C^*(a,1)$ of $A$ is linear and positive, so
$T_A(a)=T_A(a_+)-T_A(a_-)$ is self-adjoint. Since $\alpha(a)=a$, we have
$\alpha(T_A(a))=T_A(a)$, and by Lemma~\ref{lemalpha}(a) $T_A(a)\in R$. As
$T_A(a)$ commutes with $A\supseteq R$, $T_A(a)\in Z(R)$.

\emph{Step 1: property (a).} Let $x\in R$. Since $R\subseteq A$ and $T_A$ is a center-valued
quasitrace on $A$, we have $T_A(x^*x)=T_A(xx^*)\ge0$. As $x^*x,xx^*\in R_h$, formula \eqref{eqrestr}
gives $T_R(x^*x)=T_A(x^*x)$ and $T_R(xx^*)=T_A(xx^*)$. Hence $T_R(x^*x)=T_R(xx^*)\ge0$.

\emph{Step 2: property (b)} holds by \eqref{eqrestr}.

\emph{Step 3: property (c).} Let $B\subseteq R$ be a commutative real C$^*$-subalgebra,
$x=a+b$, $y=c+d\in B$ and $\lambda\in\mathbb R$. Then $a,c\in B$, and $B+iB$ is a commutative
C$^*$-subalgebra of $A$. Since $\lambda x+y=(\lambda a+c)+(\lambda b+d)$, we get
$T_R(\lambda x+y)=T_A(\lambda a+c)=\lambda T_A(a)+T_A(c)=\lambda T_R(x)+T_R(y)$.

\emph{Step 4: the finite case.} Let $T_A$ be the center-valued quasitrace of the finite
AW$^*$-algebra $A$ from \cite[Theorem~1.27]{bib3}, and put $T'=\alpha\circ T_A\circ\alpha$. By
Lemma~\ref{lemalpha}, $\alpha$ is a complex-linear isometric involutive $*$-anti-automorphism which
preserves positivity, commutative C$^*$-subalgebras and the center. Hence $T'$ is a center-valued
quasitrace,
\[
T'(z^*z)=\alpha\big(T_A(\alpha(z)\alpha(z)^*)\big)=\alpha\big(T_A(\alpha(z)^*\alpha(z))\big)=T'(zz^*),
\]
$T'$ is faithful, order-preserving and norm continuous, $T'(z)=z$ for $z\in Z(A)$, and for
$h\in Z(A)_h$ we have $T'(hx)=\alpha\big(\alpha(h)T_A(\alpha(x))\big)=T'(x)h=hT'(x)$. Further,
$D'(p)=\alpha(D_A(\alpha(p)))$ is again a center-valued dimension function on $A$ ($\alpha$ preserves
orthogonality, equivalence and suprema of projections), so $D'=D_A$ by uniqueness \cite{bib5}, i.e.
$T'|_{P(A)}=D_A$. By the uniqueness in \cite[Theorem~1.27]{bib3}, $T'=T_A$.
\end{proof}

Conversely, a center-valued quasitrace on $R$ can be extended to $A$ only partially in general.

\begin{proposition}\label{propbar}
Let $T$ be a center-valued quasitrace on $R$, and let $T_c\colon A\to Z(A)$ be defined by
\[
T_c(x+iy)=T(x)+iT(y)\qquad (x,y\in R).
\]
Then:
\begin{itemize}
\item[(1)] $T_c(a+ib)=T_c(a)+iT_c(b)$ for $a,b\in A_h$, and
$T_c\circ\alpha=\alpha\circ T_c$;
\item[(2)] for $z=c+id$ $(c,d\in R)$ we have $T_c(z^*z)=T(c^*c+d^*d)\ge0$ and
$T_c(zz^*)=T(cc^*+dd^*)$;
\item[(3)] $T_c$ is linear on every commutative C$^*$-subalgebra $B_c$ of $A$ with
$\alpha(B_c)=B_c$;
\item[(4)] if $T$ is linear, then $T_c$ is a center-valued trace on $A$.
\end{itemize}
\end{proposition}

\begin{proof}
(1) Let $x=a+ib$, $y=c+id\in A_h$ with $a,c\in R_h$, $b,d\in R_k$. Since $T(b)=T(d)=0$,
$T_c(x+iy)=T(a-d)+iT(b+c)=T(a)+iT(c)=T_c(x)+iT_c(y)$. For $x,y\in R$, the
elements $T(x)=T(x^*)$ and $T(y)=T(y^*)$ lie in $Z(R)_h$ (Step~0 of Theorem~\ref{thmrestr} applies to
$T$ as well), so $T_c(\alpha(x+iy))=T(x)+iT(y)=\alpha\big(T_c(x+iy)\big)$.

(2) $z^*z=(c^*c+d^*d)+i(c^*d-d^*c)$ and $zz^*=(cc^*+dd^*)+i(dc^*-cd^*)$ with
$c^*d-d^*c,\ dc^*-cd^*\in R_k$; apply the definition and $T(R_k)=0$.

(3) If $\alpha(B_c)=B_c$, then by Lemma~\ref{lemalpha}(c) $B_c=B+iB$ with $B=B_c\cap R$, a
commutative real C$^*$-subalgebra of $R$. For $x=a+ib$, $y=c+id$ $(a,b,c,d\in B)$ and
$\lambda=\lambda_1+i\lambda_2\in\mathbb C$, the linearity of $T$ on $B$ gives
$T_c(\lambda x+y)=T(\lambda_1a-\lambda_2b+c)+iT(\lambda_1b+\lambda_2a+d)=\lambda T_c(x)+T_c(y)$.

(4) If $T$ is linear, $T_c$ is complex linear, and
$T(c^*c+d^*d)=T(c^*c)+T(d^*d)=T(cc^*)+T(dd^*)=T(cc^*+dd^*)$; now apply (2).
\end{proof}

\begin{proposition}\label{propC}
Let $R$ be a finite real AW$^*$-algebra such that $A=R+iR$ is a finite AW$^*$-algebra, and let $T$,
$T_A$ be the center-valued quasitraces of $R$ and $A$ (Theorem~\ref{thmT} and \cite[Theorem~1.27]{bib3}).
Then $T_A\circ\alpha=\alpha\circ T_A$ and $T_A(a)=T(a)$ for all $a\in R_h$.
\end{proposition}

\begin{proof}
By Theorem~\ref{thmrestr}, $T_A\circ\alpha=\alpha\circ T_A$ and $T_R(a+b)=T_A(a)$ is a center-valued
quasitrace on $R$; it is norm continuous because $T_A$ is. For a projection $p\in R$,
$T_R(p)=D_A(p)$, and $p\mapsto D_A(p)$ is a center-valued dimension function on $R$: its values lie
in $Z(R)$ (Step~0 of Theorem~\ref{thmrestr}), it is invariant under equivalence in $R$, completely
additive (suprema of projections of $R$ computed in $R$ and in $A$ coincide by
Lemma~\ref{lemsup}), and $D_A(h)=h$ for
central projections $h\in Z(R)\subseteq Z(A)$. By uniqueness \cite[Theorem~3]{bib6}, $D_A|_{P(R)}=D$. If
$a=\sum_k\lambda_kp_k\in R_h$ has finite spectrum, then $T_R(a)=\sum_k\lambda_kD(p_k)=T(a)$. By
Lemma~\ref{lemspec} below, such elements are norm dense in $R_h$, and since $T_R$ and $T$ are
continuous, $T_R=T$ on $R_h$.
\end{proof}

\begin{remark}\label{remopen1}
We do not know whether the extension $T_c$ of Proposition~\ref{propbar} is always a
center-valued quasitrace on $A$, i.e. whether $T(c^*c+d^*d)=T(cc^*+dd^*)$ for all $c,d\in R$ and
whether $T_c$ is linear on all commutative C$^*$-subalgebras of $A$. For scalar quasitraces, the
extension $\tau_c(x+iy)=\tau(x)+i\tau(y)$ is studied in \cite[Theorem~3.4]{bib7}; in the present paper we use
instead the extension of Lemma~\ref{lemext}.
\end{remark}

\section{Monotonicity and continuity of quasitraces}

For $\delta>0$ let $g_\delta$ be the continuous function on $\mathbb R$ which is $0$ on
$(-\infty,\delta/2]$, linear on $[\delta/2,\delta]$ and $1$ on $[\delta,\infty)$ (cf.
\cite[I.1.1(c)]{bib1}). The following lemma is the real analogue of \cite[Lemma~II.2.1]{bib1}; for $t=0$ it is
exactly that lemma.

\begin{lemma}\label{lemBH}
Let $R$ be a unital real C$^*$-algebra, let $a,b\in R$ with $0\le a\le b$, and let $t\ge0$ and
$\varepsilon>0$. Then there exists $x\in R$ such that
\[
x^*x=g_\varepsilon\big((a-t)_+\big)\qquad\text{and}\qquad g_{\varepsilon/8}\big((b-t)_+\big)\,x=x .
\]
In particular, $xx^*$ commutes with $g_{\varepsilon/8}((b-t)_+)$ and
$0\le xx^*\le g_{\varepsilon/8}((b-t)_+)$.
\end{lemma}

\begin{proof}
Put $r=g_\varepsilon((a-t)_+)$, $e=g_{\varepsilon/4}((b-t)_+)$, $e'=g_{\varepsilon/8}((b-t)_+)$ and
$c=er\in R$. Then $0\le r,e,e'\le1$ and $e'e=e$. Let $\mu=t+\frac\varepsilon2$,
$\lambda=t+\frac\varepsilon4$ and $\delta=1-\lambda/\mu>0$.

\emph{Step 1: $c^*c\ge\delta r^2$.} Both sides belong to $R$, and positivity of an element of $R$
does not change if $R$ is regarded as a subalgebra of $A=R+iR$ or of the enveloping W$^*$-algebra
$W$ of $A$. In $W$ let $p$ be the spectral projection of $a$ for $[\mu,\infty)$ and $q$ the spectral
projection of $b$ for $(\lambda,\infty)$. Since $a\ge ap\ge\mu p$, we have
$p\le\mu^{-1}a\le\mu^{-1}b$, and since $(1-q)b(1-q)\le\lambda(1-q)$,
\[
(1-q)p(1-q)\le\mu^{-1}(1-q)b(1-q)\le\tfrac\lambda\mu(1-q).
\]
Hence $\|p(1-q)p\|=\|(1-q)p(1-q)\|\le\lambda/\mu$, i.e. $pqp\ge\delta p$ (cf. \cite[Lemma~II.1.2]{bib1}).
Moreover $r=rp=pr$, since $r$ vanishes on the spectral subspace of $a$ for $(-\infty,\mu)$, and
$e^2\ge q$, because $e$ commutes with $q$, $0\le e\le1$ and $e=1$ on the range of $q$. Therefore
\[
c^*c=re^2r\ge rqr=r\,pqp\,r\ge\delta\,rpr=\delta r^2 .
\]
Put $s=(c^*c)^{1/2}\in R$ and $\kappa=\delta^{-1/2}$. By the operator monotonicity of
$u\mapsto u^{1/2}$ we get $r\le\kappa s$.

\emph{Step 2: two estimates.} For every bounded continuous function $k$ on $[0,\infty)$ we have
\[
\|c\,k(s)\,r^{1/2}\|=\|s\,k(s)\,r^{1/2}\|,\qquad\text{since}\quad \|cy\|^2=\|y^*c^*cy\|=\|sy\|^2 .
\]
For every
continuous function $h$ on $[0,\infty)$, the inequality $r\le\kappa s$ gives
\begin{equation}\label{eqBH}
\|h(s)\,r^{1/2}\|^2=\|h(s)\,r\,h(s)\|\le\kappa\,\|h(s)\,s\,h(s)\|=\kappa\sup_{u\in\mathrm{sp}(s)}u\,h(u)^2 .
\end{equation}

\emph{Step 3: construction of $x$.} Put $x_n=c\,(s+\frac1n)^{-1}r^{1/2}\in R$. For $m>n$, Step~2
with $h(u)=u\big((u+\frac1n)^{-1}-(u+\frac1m)^{-1}\big)$ gives
$\|x_n-x_m\|^2\le\kappa\sup_u u\,h(u)^2$. Since $|h(u)|\le\frac{1/n}{u+1/n}$, we have
$u\,h(u)^2\le\frac{u\,(1/n)^2}{(u+1/n)^2}\le\frac1{4n}$. Hence $(x_n)$ is a Cauchy sequence, and
$x=\lim_n x_n$ exists in $R$.

\emph{Step 4: properties of $x$.} We have $x_n^*x_n=r^{1/2}k_n(s)r^{1/2}$ with
$k_n(u)=u^2(u+\frac1n)^{-2}$, so by \eqref{eqBH} with $h=(1-k_n)^{1/2}$,
\[
\|r-x_n^*x_n\|=\|(1-k_n(s))^{1/2}r^{1/2}\|^2\le\kappa\sup_{u\ge0}\frac{u\,(2u+\frac1n)\frac1n}{(u+\frac1n)^2}
\le\frac{2\kappa}{n}.
\]
Hence $x^*x=r$. Since $e'c=e'er=er=c$, we get $e'x_n=x_n$ and therefore $e'x=x$. Finally,
$e'xx^*=xx^*=(e'xx^*)^*=xx^*e'$ and $\|xx^*\|=\|r\|\le1$; in the commutative C$^*$-algebra
generated by $xx^*$, $e'$ and $1$ this gives $0\le xx^*\le e'$.
\end{proof}

\begin{theorem}\label{thmmon}
Let $\tau$ be a quasitrace on a unital real C$^*$-algebra $R$. Then $\tau$ is order-preserving on
$R_h$, and
\[
|\tau(x)-\tau(y)|\le\tau(1)\,\|x-y\|\qquad (x,y\in R).
\]
\end{theorem}

\begin{proof}
For $c\in R_+$ let $\mu_c$ be the measure of Lemma~\ref{lembasic}(a) on $X=\mathrm{sp}(c)$ (with
$C=C^*(c,1)$, $\hat c(s)=s$), and put $m_c(t)=\mu_c\big((t,\infty)\big)$, $t\ge0$. By Tonelli's
theorem,
\begin{equation}\label{eqlayer}
\tau(c)=\int_X s\,d\mu_c(s)=\int_0^\infty m_c(t)\,dt .
\end{equation}
Moreover, for fixed $t\ge0$ we have $g_\varepsilon((s-t)_+)\uparrow\chi_{(t,\infty)}(s)$ as
$\varepsilon\downarrow0$, so by monotone convergence
\begin{equation}\label{eqmc}
m_c(t)=\lim_{\varepsilon\to0}\tau\big(g_\varepsilon((c-t)_+)\big),\qquad
\tau\big(g_\delta((c-t)_+)\big)\le m_c(t)\quad(\delta>0).
\end{equation}
Let $0\le a\le b$, $t\ge0$ and $\varepsilon>0$, and let $x$ be as in Lemma~\ref{lemBH}. Since $xx^*$ and $g_{\varepsilon/8}((b-t)_+)$ lie in a commutative real C$^*$-subalgebra
and $xx^*\le g_{\varepsilon/8}((b-t)_+)$, Lemma~\ref{lembasic}(a) and \eqref{eqmc} give
\[
\tau\big(g_\varepsilon((a-t)_+)\big)=\tau(x^*x)=\tau(xx^*)\le\tau\big(g_{\varepsilon/8}((b-t)_+)\big)\le m_b(t).
\]
Letting $\varepsilon\to0$ we get $m_a(t)\le m_b(t)$ for all $t\ge0$, and \eqref{eqlayer} gives
$\tau(a)\le\tau(b)$. If $a\le b$ are arbitrary elements of $R_h$ and $s=\|a\|$, then
$0\le a+s1\le b+s1$, and Lemma~\ref{lembasic}(a) gives $\tau(a)\le\tau(b)$.

Now let $x=a+b$ and $y=c+d$ with $a,c\in R_h$, $b,d\in R_k$. Then $\tau(x)-\tau(y)=\tau(a)-\tau(c)$,
and from $c-\|a-c\|1\le a\le c+\|a-c\|1$, monotonicity and Lemma~\ref{lembasic}(a) we get
$|\tau(a)-\tau(c)|\le\tau(1)\|a-c\|$. Since $a-c=\frac{(x-y)+(x-y)^*}{2}$, $\|a-c\|\le\|x-y\|$.
\end{proof}

\begin{remark}\label{remmon}
The proof of Theorem~\ref{thmmon} uses only Lemma~\ref{lemBH} and the commutative theory, and it
applies verbatim to quasitraces on unital complex C$^*$-algebras. In particular, every quasitrace
$\tau$ on a unital C$^*$-algebra is order-preserving on the self-adjoint part and satisfies
$|\tau(x)-\tau(y)|\le\tau(1)\|x-y\|$. For complex C$^*$-algebras, monotonicity on the positive part
is obtained in \cite[Theorem~II.2.2]{bib1} via the rank function $D_\tau$ (using \cite[Lemma~II.2.1]{bib1}, the case
$t=0$ of Lemma~\ref{lemBH}), and the Lipschitz estimate in \cite[Corollary~II.2.5]{bib1}; the novelty of the
argument above is the parametrized Lemma~\ref{lemBH} and the layer-cake formula \eqref{eqlayer}, which
give both properties at once, without passing through rank functions or $2\times2$ matrices.
\end{remark}
In real AW$^*$-algebras we shall need the following approximation property. It is well known; we include
a proof for completeness.

\begin{lemma}\label{lemspec}
{\rm (cf. \cite{bib5} for the complex case and \cite[proof of Lemma~7.5]{bib13})} Let $R$ be a real AW$^*$-algebra and $a\in R_h$. Then $W=\{a\}''$ is a commutative real
AW$^*$-subalgebra of $R$ containing the spectral projections $E_{(\lambda,\infty)}(a)$, and $a$ is a norm
limit of real linear combinations of finitely many pairwise orthogonal projections of $W$.
\end{lemma}

\begin{proof}
Since $\{a\}\subseteq\{a\}'$, we have $W=\{a\}''\subseteq\{a\}'=W'$, so $W$ is commutative. As the
commutant of the self-adjoint set $\{a\}'$, $W$ is a Baer $*$-subring of $R$ which contains the right
projections (computed in $R$) of its elements \cite[\S4, Proposition~7, and \S3, Proposition~3]{bib5}; in particular
$E_{(\lambda,\infty)}(a)=\mathrm{RP}\big((a-\lambda1)_+\big)\in W$. The self-adjoint part $W_h$ is a
commutative real C$^*$-algebra with trivial involution, hence $W_h\cong C_{\mathbb R}(X)$ for a compact
Hausdorff space $X$, and every projection of $W$ corresponds to $\chi_V$ for a clopen set
$V\subseteq X$.

Let $f\in W_h$ and $e=\mathrm{RP}(f)=\chi_V$. For $g\in W_h$ we have $fg=0$ if and only if $g$
vanishes on $\overline{\{f\ne0\}}$, while $g\in(1-e)W$ if and only if $g$ vanishes on $V$. Since the
right annihilator of $f$ in $W$ is $(1-e)W$, the closed sets $\overline{\{f\ne0\}}$ and $V$ have the
same functions vanishing on them; by Urysohn's lemma, $V=\overline{\{f\ne0\}}$. Consequently
$E_{(\lambda,\infty)}(a)=\chi_{V_\lambda}$ with the clopen set
\[
V_\lambda=\overline{\{t\in X:\ \hat a(t)>\lambda\}}\subseteq\{t\in X:\ \hat a(t)\ge\lambda\},
\]
and $V_\mu\subseteq V_\lambda$ for $\lambda\le\mu$.

Replacing $a$ by $a+\|a\|1$ we may assume $a\ge0$. Let $0=\lambda_0<\lambda_1<\dots<\lambda_n=\|a\|$
be a partition with mesh $\delta$, put $P_k=\chi_{V_{\lambda_k}}$, $P_{n+1}=0$, and
\[
s=\sum_{k=1}^n(\lambda_k-\lambda_{k-1})P_k=\sum_{k=1}^n\lambda_k(P_k-P_{k+1}).
\]
The projections $P_k-P_{k+1}$ are pairwise orthogonal. If $\hat a(t)=0$, then $t\notin V_{\lambda_k}$
for $k\ge1$, so $\hat s(t)=0$. If $\lambda_j<\hat a(t)\le\lambda_{j+1}$, then $t\in V_{\lambda_k}$ for
$k\le j$ and $t\notin V_{\lambda_k}$ for $k\ge j+2$ (because $V_{\lambda_k}\subseteq\{\hat a\ge\lambda_k\}$
and $\lambda_k>\lambda_{j+1}$), hence $\hat s(t)\in\{\lambda_j,\lambda_{j+1}\}$. In all cases
$|\hat a(t)-\hat s(t)|\le\delta$, i.e. $\|a-s\|\le\delta$.
\end{proof}

\begin{corollary}\label{corfin}
{\rm \cite[Corollary~1]{bib6}, \cite[Corollary~6]{bib15}} A real AW$^*$-algebra $R$ is finite if and only if it has a faithful family of
quasitraces, i.e. a family $(\tau_i)_{i\in I}$ of quasitraces such that $\tau_i(x^*x)=0$ for all
$i\in I$ implies $x=0$.
\end{corollary}

\begin{proof}
If $R$ is finite, let $T$ be as in Theorem~\ref{thmT}. Since $T(x)\in Z(R)_h$ and
$Z(R)_h\cong C_{\mathbb R}(Y)$ for a compact space $Y$, the functions $\tau_y(x)=T(x)(y)$, $y\in Y$,
are quasitraces, and the family $(\tau_y)$ is faithful by property~1. Conversely, let
$(\tau_i)$ be a faithful family and $v^*v=1$. Then $1-vv^*$ is a projection, and by
Lemma~\ref{lembasic}(a) $\tau_i(1-vv^*)=\tau_i(1)-\tau_i(vv^*)=\tau_i(v^*v)-\tau_i(vv^*)=0$ for all
$i$; hence $vv^*=1$.
\end{proof}

\begin{remark}\label{remphiT}
Let $R$ be a finite real AW$^*$-algebra such that $R+iR$ is a (finite) AW$^*$-algebra. By
\cite[Theorem~6, Corollary~2]{bib6} (see also \cite[Theorem~8, Corollary~9]{bib15}), every quasitrace on $R$ is of the
form $\phi\circ T$ and is an $n$-quasitrace for every $n$; Theorem~\ref{thmphiT} and
Corollary~\ref{cornq} below give a self-contained proof for $2$-quasitraces. In \cite[Theorems~7.30,
7.31]{bib13} the same conclusions are obtained for arbitrary finite real AW$^*$-algebras; see Section~\ref{sec:A}.
In particular, a finite real AW$^*$-factor has a unique normalized quasitrace (for factors the
complexification is automatically an AW$^*$-factor by \cite[Corollary~7.7]{bib13}).
\end{remark}

\begin{theorem}\label{thmphiT}
Let $R$ be a finite real AW$^*$-algebra such that $A=R+iR$ is a finite AW$^*$-algebra, let $T$ be the
center-valued quasitrace of Theorem~\ref{thmT}, and let $\tau$ be a $2$-quasitrace on $R$. Then
$\tau$ has a unique representation $\tau=\phi\circ T$, where $\phi$ is a positive linear functional on
$Z(R)$ with $\phi(Z(R)_k)=\{0\}$.
\end{theorem}

\begin{proof}
\emph{Existence.} Let $\tilde\tau$ be the quasitrace on $A$ of Lemma~\ref{lemext}, and let $T_A$ be the
center-valued quasitrace of $A$ (by the uniqueness in \cite[Theorem~1.27]{bib3} it coincides with the
center-valued quasitrace of \cite[\S II.1]{bib1}). By \cite[Theorem~II.1.7]{bib1} there is a positive linear functional
$\phi_c$ on $Z(A)$ such that $\tilde\tau=\phi_c\circ T_A$. Put $\phi(z)=\phi_c\big(\frac{z+z^*}{2}\big)$
$(z\in Z(R))$. Then $\phi$ is a real positive linear functional on $Z(R)$ with $\phi(Z(R)_k)=\{0\}$.
Let $x=a+b\in R$ with $a\in R_h$, $b\in R_k$. Since $T(x)=T(a)\in Z(R)_h$, Lemma~\ref{lemext} and
Proposition~\ref{propC} give
\[
\tau(x)=\tau(a)=\tilde\tau(a)=\phi_c\big(T_A(a)\big)=\phi_c\big(T(a)\big)=\phi\big(T(x)\big).
\]

\emph{Uniqueness.} If $\tau=\psi\circ T$ with $\psi(Z(R)_k)=\{0\}$, then for $z\in Z(R)_h$ we have
$\psi(z)=\psi(T(z))=\tau(z)=\phi(z)$; since $Z(R)=Z(R)_h+Z(R)_k$, $\psi=\phi$.
\end{proof}

\begin{corollary}\label{cornq}
Let $R$ be a finite real AW$^*$-algebra such that $A=R+iR$ is a finite AW$^*$-algebra, and let $\tau$
be a quasitrace on $R$ of the form $\tau=\phi\circ T$, where $\phi$ is a positive linear functional on
$Z(R)$ (by Theorem~\ref{thmphiT}, every $2$-quasitrace on $R$ is of this form). Then $\tau$ is an
$n$-quasitrace for every $n\in\mathbb N$.
\end{corollary}

\begin{proof}
Fix $n\ge2$. The complexification of $M_n(R)$ is $M_n(A)$, which is a finite AW$^*$-algebra
\cite[\S62]{bib5}. Since $M_n(R)=\{Z\in M_n(A):\ \alpha_n(Z)=Z^*\}$ for the complex-linear involutive
$*$-anti-automorphism $\alpha_n([z_{ij}])=[\alpha(z_{ji})]$ of $M_n(A)$, Lemma~\ref{lemform} shows that
$M_n(R)$ is a finite real AW$^*$-algebra. Its center is $Z(R)\otimes1$, which we
identify with $Z(R)$. Let $T_n$ and $D_n$ be the center-valued quasitrace and the center-valued
dimension function of $M_n(R)$, and put $S(x)=n\,T_n(x\otimes e_{11})$ $(x\in R)$.

We show that $S=T$. The map $x\mapsto x\otimes e_{11}$ is a real $*$-homomorphism, so $S$ is linear
on commutative real C$^*$-subalgebras of $R$, $S(a+b)=S(a)$ for $a\in R_h$, $b\in R_k$, and $S$ is
norm continuous. For projections $p\in R$ put $D'(p)=nD_n(p\otimes e_{11})$. Equivalence,
orthogonality and suprema of projections are preserved by $p\mapsto p\otimes e_{11}$ (suprema of
subprojections of $1\otimes e_{11}$ computed in $(1\otimes e_{11})M_n(R)(1\otimes e_{11})\cong R$ and in
$M_n(R)$ coincide), so $D'$ is equivalence-invariant and completely additive. If $h$ is a central
projection of $R$, then $h\otimes1=\sum_jh\otimes e_{jj}$ and $h\otimes e_{jj}\sim h\otimes e_{11}$,
so $h=D_n(h\otimes1)=nD_n(h\otimes e_{11})=D'(h)$. By uniqueness \cite[Theorem~3]{bib6}, $D'=D$, i.e.
$S|_{P(R)}=D$. If $a\in R_h$ has finite spectrum, then $S(a)=T(a)$; by Lemma~\ref{lemspec} and
continuity, $S=T$ on $R_h$, hence on $R$.

Now $\tau_n=n\,\phi\circ T_n$ is a quasitrace on $M_n(R)$, and
$\tau_n(x\otimes e_{11})=\phi(S(x))=\phi(T(x))=\tau(x)$ $(x\in R)$.
\end{proof}

\section{Rank functions and the kernel of a quasitrace}

\begin{definition}\label{defrank}
{\rm \cite[Definition~10]{bib15}} Let $R$ be a real C$^*$-algebra. A \emph{rank function} on $R$ is a map
$D\colon R\to[0,1]$ such that
\begin{itemize}
\item[(i)] $D$ is normalized: $\sup_{x\in R}D(x)=1$;
\item[(ii)] $D(x+y)=D(x)+D(y)$ whenever $x\perp y$, i.e. $x^*y=xy^*=0$;
\item[(iii)] $D(x)=D(x^*x)=D(xx^*)=D(x^*)$ for all $x\in R$;
\item[(iv)] $D(a)\le D(b)$ whenever $0\le a\le b$;
\item[(v)] $D(x)\le D(y)$ whenever $x\precsim y$ (for arbitrary, not necessarily positive, elements),
i.e. there are sequences
$(s_n)$, $(t_n)$ in $R$ with $s_nyt_n\to x$ in norm.
\end{itemize}
If condition (i) is omitted and $D$ takes values in $[0,\infty)$, $D$ is called an
\emph{unnormalized} rank function. A \emph{dimension function} is a map
$D\colon\bigcup_{n\in\mathbb N}M_n(R)\to[0,\infty)$ satisfying (ii)--(v) and $D(1)=1$.
(For unital $R$, conditions (iv), (v) give $D(x)\le D(1)$ for all $x$, so (i) is equivalent to
$D(1)=1$.)
A rank (dimension) function is called \emph{subadditive} if $D(x+y)\le D(x)+D(y)$ for all
$x,y$, \emph{weakly subadditive} if this holds for all commuting positive $x,y$, and
\emph{lower semicontinuous} if $D(x)\le\liminf_n D(x_n)$ whenever $x_n\to x$ in norm. For complex
C$^*$-algebras these notions are defined in the same way.
\end{definition}

\begin{theorem}\label{thmrank}
Let $R$ be a unital real C$^*$-algebra, let $QT(R)$ be the set of all quasitraces on $R$, and let
$F(R)$ be the set of all lower semicontinuous, weakly subadditive, unnormalized rank functions on
$R$. For $\tau\in QT(R)$ and $x\in R$ put
\[
D_\tau(x)=\lim_{\varepsilon\to0}\tau\big(f_\varepsilon(x^*x)\big),\qquad
f_\varepsilon(t)=\min(t/\varepsilon,1)\quad (t\ge0).
\]
Then the following assertions hold.
\begin{itemize}
\item[(a)] The limit exists, $0\le D_\tau(x)\le\tau(1)$, $D_\tau$ satisfies conditions (ii) and
(iii) of Definition~\ref{defrank} and is weakly subadditive, and
\begin{equation}\label{eq11}
\tau(a)=\int_0^\infty D_\tau\big((a-t)_+\big)\,dt\qquad (a\in R_+).
\end{equation}
In particular, the map $\tau\mapsto D_\tau$ is injective on $QT(R)$.
\item[(b)] $D_\tau\in F(R)$, i.e. $D_\tau$ is, in addition, lower semicontinuous and satisfies
conditions (iv) and (v) of Definition~\ref{defrank}.
\item[(c)] The map $\tau\mapsto D_\tau$ is an affine bijection of $QT(R)$ onto $F(R)$; the inverse map
is given by $D\mapsto\tau_D$, where $\tau_D(a)=\int_0^\infty D\big((a-t)_+\big)\,dt$ for $a\in R_+$.
\item[(d)] If $\tau$ is a $2$-quasitrace, then $D_\tau$ is subadditive.
\end{itemize}
\end{theorem}

\begin{proof}
The proof can be carried out in two ways: directly, using only conditions (i$'$)--(iii$'$) and
functional calculus in commutative real C$^*$-subalgebras of $R$ (Case~1), or by passing to the
complexification $A=R+iR$ and using the corresponding complex result \cite[Theorem~II.2.2]{bib1}
(Case~2). Case~1 gives (a)--(d); besides Lemma~\ref{lemBH} and Theorem~\ref{thmmon} it uses only
the commutative theory of \cite[\S I.2]{bib1}. Case~2 gives another proof of (a) and (b) for
$2$-quasitraces.

Throughout the proof, $C\cong C_{\mathbb R}(X)$ denotes an algebra as in
Lemma~\ref{lembasic}(a), and $\mu_C$ the measure of \eqref{eqmeas}.

\smallskip
\noindent{Case 1 (direct proof).} \emph{Step 1: existence of the limit.} Let $c\ge0$ belong to an algebra $C$ as above. Since
$f_\varepsilon(t)\uparrow\chi_{(0,\infty)}(t)$ for $t\ge0$ as $\varepsilon\downarrow0$, the monotone
convergence theorem and \eqref{eqmeas} give
\begin{equation}\label{eq13}
\lim_{\varepsilon\to0}\tau\big(f_\varepsilon(c)\big)
=\lim_{\varepsilon\to0}\tau\big(f_\varepsilon(c^2)\big)
=\mu_C\big(\{s\in X:\ \hat c(s)>0\}\big).
\end{equation}
Taking $c=x^*x$ and $C=C^*(x^*x,1)$, we see that the limit defining $D_\tau(x)$ exists and
$0\le D_\tau(x)\le\mu_C(X)=\tau(1)$. Moreover, by \eqref{eq13},
\begin{equation}\label{eq14}
D_\tau(c)=\mu_C\big(\{s\in X:\ \hat c(s)>0\}\big)
\end{equation}
for every $c\ge0$ in any such algebra $C$.

\emph{Step 2: condition (iii).} By \eqref{eq13}, $D_\tau(x)=D_\tau(x^*x)$, and similarly
$D_\tau(x^*)=D_\tau(xx^*)$. It remains to show that $D_\tau(x)=D_\tau(x^*)$. Fix $\varepsilon>0$
and let
\[
h(t)=\Big(\frac{f_\varepsilon(t)}{t}\Big)^{1/2}\quad(t>0),\qquad h(0)=\varepsilon^{-1/2}.
\]
Since $f_\varepsilon(t)/t=\varepsilon^{-1}$ on $(0,\varepsilon]$ and $=t^{-1}$ on $[\varepsilon,\infty)$,
$h$ is continuous on $[0,\infty)$ and $t\,h(t)^2=f_\varepsilon(t)$. Put $y=x\,h(x^*x)\in R$. Then
$y^*y=h(x^*x)\,x^*x\,h(x^*x)=f_\varepsilon(x^*x)$ and, by Lemma~\ref{lembasic}(c),
$yy^*=x\,h^2(x^*x)\,x^*=(th^2)(xx^*)=f_\varepsilon(xx^*)$. By (i$'$),
$\tau\big(f_\varepsilon(x^*x)\big)=\tau\big(f_\varepsilon(xx^*)\big)$, and letting
$\varepsilon\to0$ we obtain $D_\tau(x)=D_\tau(x^*)$.

\emph{Step 3: condition (ii).} Let $x\perp y$, i.e. $x^*y=xy^*=0$, and put $a=x^*x$, $b=y^*y$.
Then $(x+y)^*(x+y)=a+b$ and $ab=x^*(xy^*)y=0=ba$. Let $C=C^*(a,b,1)$. Since $\hat a\hat b=0$,
the set $\{\hat a+\hat b>0\}$ is the disjoint union of $\{\hat a>0\}$ and $\{\hat b>0\}$, so
Step~2 and \eqref{eq14} give
\[
D_\tau(x+y)=D_\tau(a+b)=D_\tau(a)+D_\tau(b)=D_\tau(x)+D_\tau(y).
\]

\emph{Step 4: weak subadditivity.} Let $a,b\ge0$ commute and let $C=C^*(a,b,1)$. Since
$\{\hat a+\hat b>0\}=\{\hat a>0\}\cup\{\hat b>0\}$, \eqref{eq14} gives
$D_\tau(a+b)\le D_\tau(a)+D_\tau(b)$. If, in addition, $a\le b$, then
$\{\hat a>0\}\subseteq\{\hat b>0\}$ and hence $D_\tau(a)\le D_\tau(b)$; thus condition (iv) holds
for commuting pairs.

\emph{Step 5: formula \eqref{eq11}.} Let $a\in R_+$ and $C=C^*(a,1)$; then $X=\mathrm{sp}(a)\subseteq
[0,\|a\|]$ and $\hat a(s)=s$. For $t\ge0$ the element $(a-t)_+$ belongs to $C$ and corresponds to
the function $s\mapsto\max(s-t,0)$, so $D_\tau\big((a-t)_+\big)=\mu_C\big(\{s>t\}\big)$ by
\eqref{eq14}. By Tonelli's theorem and \eqref{eqmeas},
\begin{align*}
\int_0^\infty D_\tau\big((a-t)_+\big)\,dt&=\int_0^\infty\mu_C\big(\{s>t\}\big)\,dt\\
&=\int_X\int_0^\infty\chi_{[0,s)}(t)\,dt\,d\mu_C(s)=\int_X s\,d\mu_C(s)=\tau(a).
\end{align*}

\emph{Step 6: injectivity.} Let $\tau,\sigma\in QT(R)$ and $D_\tau=D_\sigma$. By Step~5,
$\tau(a)=\sigma(a)$ for all $a\in R_+$. If $a\in R_h$, then $a=a_+-a_-$ with
$a_\pm\in C^*(a,1)$, and the linearity of $\tau$ and $\sigma$ on $C^*(a,1)$ gives
$\tau(a)=\sigma(a)$. Finally, if $x=a+b$ with $a\in R_h$, $b\in R_k$, then by (ii$'$)
$\tau(x)=\tau(a)=\sigma(a)=\sigma(x)$. Hence $\tau=\sigma$, and (a) is proved.

\emph{Step 7: condition (iv).} By Step~1 we also have $D_\tau(c)=\lim_{\varepsilon\to0}\tau(g_\varepsilon(c))$
for $c\ge0$, since $g_\varepsilon\uparrow\chi_{(0,\infty)}$ on $[0,\infty)$, and
$\tau(g_\delta(c))\le D_\tau(c)$ for every $\delta>0$. Let $0\le a\le b$ and $\varepsilon>0$, and let
$x$ be as in Lemma~\ref{lemBH} (with $t=0$). Since $xx^*$ and $g_{\varepsilon/8}(b)$ lie in a
commutative real C$^*$-subalgebra and $xx^*\le g_{\varepsilon/8}(b)$,
\[
\tau\big(g_\varepsilon(a)\big)=\tau(x^*x)=\tau(xx^*)\le\tau\big(g_{\varepsilon/8}(b)\big)\le D_\tau(b).
\]
Letting $\varepsilon\to0$ we obtain $D_\tau(a)\le D_\tau(b)$. Together with Step~2, this gives
\begin{equation}\label{eq14a}
D_\tau(zy)\le D_\tau(y),\qquad D_\tau(yz)\le D_\tau(y)\qquad (y,z\in R):
\end{equation}
indeed, $(zy)^*(zy)=y^*z^*zy\le\|z\|^2y^*y$, so $D_\tau(zy)=D_\tau(y^*z^*zy)\le D_\tau(y^*y)=D_\tau(y)$,
and $D_\tau(yz)=D_\tau(z^*y^*)\le D_\tau(y^*)=D_\tau(y)$.

\emph{Step 8: lower semicontinuity} (cf. \cite[Proposition~I.1.5]{bib1}). Let $x_n\to x$ in $R$. Since
$D_\tau(x_n)=D_\tau(x_n^*x_n)$ and $x_n^*x_n\to x^*x$, we may assume $x_n,x\ge0$. Fix $\delta>0$ and
put $z=g_\delta(x)$, $u=g_{\delta/2}(x)$, $w_n=g_{\delta/2}(x_n)$; then $uz=z$ and $w_n\to u$ in norm.
For $n$ so large that $\|w_n-u\|\le\frac12$, the element $y_n=w_nz=(1+(w_n-u))z$ satisfies
$y_n^*y_n\ge\frac14z^2$ and $y_ny_n^*=w_nz^2w_n\le w_n^2$. By Steps~2 and~7,
\begin{align*}
D_\tau\big(g_\delta(x)\big)&=D_\tau(z^2)\le D_\tau(y_n^*y_n)=D_\tau(y_ny_n^*)\\
&\le D_\tau(w_n^2)=D_\tau\big(g_{\delta/2}(x_n)\big)\le D_\tau(x_n).
\end{align*}
Hence $D_\tau(g_\delta(x))\le\liminf_nD_\tau(x_n)$, and letting $\delta\to0$ we get
$D_\tau(x)\le\liminf_nD_\tau(x_n)$.

\emph{Step 9: condition (v).} If $s_nyt_n\to x$, then by Step~8 and \eqref{eq14a},
$D_\tau(x)\le\liminf_nD_\tau(s_nyt_n)\le D_\tau(y)$. Together with Steps~3, 4 and~7 this proves
$D_\tau\in F(R)$, i.e. (b).

\emph{Step 10: assertion (c).} By (a), (b) and Step~5, $\tau\mapsto D_\tau$ maps $QT(R)$ injectively
into $F(R)$, and it is clearly affine. Let $D\in F(R)$, and let $C\cong C_{\mathbb R}(X)$ be an algebra
as in Lemma~\ref{lembasic}(a). The function $f\mapsto D(|f|)$ on $C_{\mathbb C}(X)$ is a lower semicontinuous
subadditive (unnormalized) rank function on $C_{\mathbb C}(X)$. (For subadditivity: if $f,g\in C_{\mathbb C}(X)$,
then $0\le|f+g|\le|f|+|g|$, and $|f|,|g|$ commute, so condition (iv) and weak subadditivity of $D$ give
$D(|f+g|)\le D(|f|+|g|)\le D(|f|)+D(|g|)$.
Condition (ii) holds since $|f+g|=|f|+|g|$ and
$|f|\perp|g|$ if $\bar fg=0$; (iii) since $|f|^2=|f|^*|f|$ and $D(|f|^2)=D(|f|)$ by (iii) for $D$;
(iv) is (iv) for $D$; lower semicontinuity follows from that of $D$ and the continuity of $f\mapsto|f|$.
For (v), let $f=\lim_n s_ngt_n$ in $C_{\mathbb C}(X)$; by commutativity $|f|=\lim_n|s_n|\,|g|\,|t_n|$
with $|s_n|,|t_n|\in C_{\mathbb R}(X)=C$, so $|f|\precsim|g|$ in $R$ and $D(|f|)\le D(|g|)$ by (v) for
$D$.)
Hence, by \cite[Proposition~I.2.1]{bib1}
(applied to $D/D(1)$ if $D(1)>0$; if $D(1)=0$, then $D=0$ by (iv) and (v)) there is
a countably additive finite measure $\nu_C$ on $X$ with $D(c)=\nu_C(\{\hat c\ne0\})$ for $c\in C$.
Consequently, for $c\ge0$ in $C$,
\[
\int_X\hat c\,d\nu_C=\int_0^\infty\nu_C\big(\{\hat c>t\}\big)\,dt=\int_0^\infty D\big((c-t)_+\big)\,dt ,
\]
and the right hand side does not depend on $C$. If $c\in C$ is arbitrary and $s=\|c\|$, then
$\int_X\hat c\,d\nu_C=\int_X(\hat c+s)\,d\nu_C-sD(1)$, since $\nu_C(X)=D(1)$; hence $\int_X\hat c\,d\nu_C$
does not depend on $C$ for every $c\in R_h$. Thus $\tau_D(c)=\int_X\hat c\,d\nu_C$ $(c\in C)$
defines unambiguously a function on $R_h$, which is linear on every $C$; we extend it to $R$ by
$\tau_D(a+b)=\tau_D(a)$ $(a\in R_h,\ b\in R_k)$. Then (ii$'$) holds by definition, and (iii$'$) holds
because the self-adjoint part of a commutative $*$-subalgebra of $R$ consists of pairwise
commuting self-adjoint elements. For (i$'$), let $x\in R$ and $t>0$, put $k(s)=(s-t)_+/s$ for
$s>0$, $k(0)=0$, and $w=k(xx^*)^{1/2}x$. Then $w^*w=(x^*x-t)_+$ and $ww^*=(xx^*-t)_+$, so
$D\big((x^*x-t)_+\big)=D\big((xx^*-t)_+\big)$ by (iii), and therefore $\tau_D(x^*x)=\tau_D(xx^*)\ge0$.
Thus $\tau_D\in QT(R)$. Finally, as in Step~1,
$D_{\tau_D}(x)=\lim_{\varepsilon\to0}\int_X f_\varepsilon(\hat c)\,d\nu_C=\nu_C(\{\hat c>0\})=D(c)=D(x)$
for $c=x^*x$, and $\tau_{D_\tau}=\tau$ by \eqref{eq11}. This proves (c).

\emph{Step 11: assertion (d)} (cf. \cite[Proposition~I.1.7]{bib1}). Let $\tau_2$ be a quasitrace on
$M_2(R)$ with $\tau_2(x\otimes e_{11})=\tau(x)$. Since
$f_\varepsilon(c\otimes e_{11})=f_\varepsilon(c)\otimes e_{11}$, we have
$D_{\tau_2}(x\otimes e_{11})=D_\tau(x)$, and by (b), applied to the real C$^*$-algebra $M_2(R)$,
$D_{\tau_2}\in F(M_2(R))$. Let $x,y\in R$ and $u=x\otimes e_{11}+y\otimes e_{22}$. The two summands
of $u$ are orthogonal, and
$y\otimes e_{22}=(1\otimes e_{21})(y\otimes e_{11})(1\otimes e_{12})$,
$y\otimes e_{11}=(1\otimes e_{12})(y\otimes e_{22})(1\otimes e_{21})$; hence
$D_{\tau_2}(y\otimes e_{22})=D_{\tau_2}(y\otimes e_{11})$ by (v), and
$D_{\tau_2}(u)=D_\tau(x)+D_\tau(y)$ by (ii). Since
\[
(x+y)\otimes e_{11}=\big(1\otimes(e_{11}+e_{12})\big)\,u\,\big(1\otimes(e_{11}+e_{21})\big),
\]
property (v) gives
\begin{equation}\label{eq16}
D_\tau(x+y)\le D_\tau(x)+D_\tau(y)\qquad (x,y\in R).
\end{equation}

\smallskip
\noindent{Case 2 (via the complexification).} This gives another proof of (a) and (b)
for $2$-quasitraces.
Let $\tau$ be a $2$-quasitrace on $R$, and
let $\tau_2$ be a quasitrace on $M_2(R)$ with $\tau_2(x\otimes e_{11})=\tau(x)$ for $x\in R$.

\emph{Step 1: extension of $\tau$ to $A$.} Let $\sigma=\tilde\tau$ be the quasitrace on $A$ of
Lemma~\ref{lemext}; thus $\sigma|_R=\tau$.

\emph{Step 2: the complex case.} By \cite[Theorem~II.2.2]{bib1} (see also \cite[Theorem~2.8]{bib3}), the function
$D_\sigma(z)=\lim_{\varepsilon\to0}\sigma\big(f_\varepsilon(z^*z)\big)$ is a lower semicontinuous,
weakly subadditive, unnormalized rank function on $A$, and
$\sigma(c)=\int_0^\infty D_\sigma\big((c-t)_+\big)\,dt$ for $c\in A_+$.

\emph{Step 3: restriction to $R$.} Let $x\in R$. The element $f_\varepsilon(x^*x)$ is the same
whether it is computed in $R$ or in $A$ (approximate $f_\varepsilon$ by polynomials on
$\mathrm{sp}(x^*x)$), and it lies in $R_h$, where $\sigma=\tau$. Hence $D_\tau=D_\sigma|_R$.
Since $R_+=R\cap A_+$, the norm of $A$ extends the norm of $R$, and sequences in $R$ are sequences
in $A$, the conditions (ii)--(v), weak subadditivity and lower semicontinuity pass from $D_\sigma$
to $D_\tau$, and \eqref{eq11} follows from the corresponding formula for $\sigma$. Injectivity is
obtained from \eqref{eq11} exactly as in Step~6 of Case~1. Thus $D_\tau\in F(R)$, which proves (a)
and (b) for $2$-quasitraces.
The argument of Case~2 is summarized in the diagram
\[
\begin{tikzpicture}[node distance=14mm and 30mm, >=stealth]
\node (t) {$\tau$};
\node (s) [right=of t] {$\sigma$};
\node (Dt) [below=of t] {$D_\tau$};
\node (Ds) [below=of s] {$D_\sigma$};
\draw[|->] (t) -- node[above] {\small Lemma~\ref{lemext}} (s);
\draw[|->] (t) -- node[left] {\small Thm~\ref{thmrank}} (Dt);
\draw[|->] (s) -- node[right] {\small \cite[II.2.2]{bib1}} (Ds);
\draw[|->] (Ds) -- node[below] {\small restriction to $R$} (Dt);
\end{tikzpicture}
\]
\end{proof}

\begin{remark}\label{remrank}
Theorem~\ref{thmrank} is the real analogue of \cite[Theorem~II.2.2]{bib1}, except for the converse of (d):
in the complex case every lower semicontinuous subadditive rank function comes from a
$2$-quasitrace, which is proved in \cite{bib1} by means of the AW$^*$-envelope of \cite[\S I.4]{bib1} and
\cite[Corollary~II.1.10]{bib1}. We do not know whether this converse holds for real C$^*$-algebras.
\end{remark}

\begin{theorem}\label{thmker}
Let $\tau$ be a $2$-quasitrace on a unital real C$^*$-algebra $R$, let $D_\tau$ be as in
Theorem~\ref{thmrank}, and put
\[
I_\tau:=\{x\in R:\ \tau(x^*x)=0\}.
\]
Then the following assertions hold.
\begin{itemize}
\item[(a)] $I_\tau=\{x\in R:\ D_\tau(x)=0\}$, and $I_\tau$ is a closed two-sided ideal of $R$.
\item[(b)] $\tau(x+y)=\tau(x)$ for all $x\in R$ and $y\in I_\tau$.
\item[(c)] There exists a unique quasitrace $\tau_1$ on $R/I_\tau$ such that $\tau=\tau_1\circ\pi$,
where $\pi\colon R\to R/I_\tau$ is the quotient map; $\tau_1$ is faithful, and
$D_{\tau_1}(\pi(x))=D_\tau(x)$ for $x\in R$.
\end{itemize}
\end{theorem}

\begin{proof}
As in Theorem~\ref{thmrank}, the proof can be carried out in two ways. Case~1 is intrinsic and
follows \cite[\S I.1]{bib1} and \cite[Proposition~3.2]{bib8}; it uses only Theorem~\ref{thmrank} and
Lemma~\ref{lemBH}. Case~2 passes to the complexification $A=R+iR$ and uses the complex result
\cite[Proposition~3.2]{bib8}; it requires the additional assumption that $\tau$ is extendable
(Definition~\ref{defextend}).

\smallskip
\noindent{Case 1 (via the rank function $D_\tau$).} By Theorem~\ref{thmrank}(b),(d),
$D_\tau$ is a lower semicontinuous subadditive rank function on $R$.

\emph{Step 1: $I_\tau=\{x:\ D_\tau(x)=0\}$ and $I_\tau^*=I_\tau$.} Let $x\in R$, $c=x^*x$ and
$C=C^*(c,1)$. By \eqref{eqmeas} and \eqref{eq14},
$\tau(c)=\int_X\hat c\,d\mu_C$ and $D_\tau(x)=\mu_C\big(\{\hat c>0\}\big)$. Since $\hat c\ge0$, we
get $\tau(x^*x)=0$ if and only if $\mu_C(\{\hat c>0\})=0$, i.e. if and only if $D_\tau(x)=0$.
By (i$'$), $\tau(xx^*)=\tau(x^*x)$, hence $I_\tau^*=I_\tau$.

\emph{Step 2: $I_\tau$ is a closed two-sided ideal} (cf. \cite[p.~304]{bib1}). By \eqref{eq16},
$I_\tau$ is closed under addition. If $x\in I_\tau$ and $z\in R$, then $D_\tau(zx)=D_\tau(xz)=0$ by
\eqref{eq14a}; in particular $\lambda x\in I_\tau$ for $\lambda\in\mathbb R$. If $x_n\in I_\tau$ and
$x_n\to x$, then $D_\tau(x)\le\liminf_n D_\tau(x_n)=0$ by lower semicontinuity. This proves (a).

\emph{Step 3: assertion (b).} By Step~1 and (a), $I_\tau$ is a closed self-adjoint two-sided ideal,
so $R/I_\tau$ is a real C$^*$-algebra and $\pi$ is a $*$-homomorphism which commutes with the
continuous functional calculus. If $c\in R$ and $w\in I_\tau$, then \eqref{eq16} gives
$D_\tau(c+w)\le D_\tau(c)$ and $D_\tau(c)\le D_\tau(c+w)+D_\tau(-w)=D_\tau(c+w)$ (cf.
\cite[Lemma~I.1.15]{bib1}), i.e.
\begin{equation}\label{eq17}
D_\tau(c+w)=D_\tau(c)\qquad (c\in R,\ w\in I_\tau).
\end{equation}
Let $a\in R_h$, $h\in I_\tau\cap R_h$, $s=\|a\|+\|h\|$, and put $c=a+s1$, $c'=a+h+s1$; then
$c,c'\ge0$. For $t\ge0$ we have
$\pi\big((c'-t)_+\big)=\big(\pi(c')-t\big)_+=\big(\pi(c)-t\big)_+=\pi\big((c-t)_+\big)$, so
$(c'-t)_+-(c-t)_+\in I_\tau$, and \eqref{eq17} gives
$D_\tau\big((c'-t)_+\big)=D_\tau\big((c-t)_+\big)$. By \eqref{eq11}, $\tau(c')=\tau(c)$. Since
$\tau$ is linear on $C^*(c,1)$ and on $C^*(c',1)$, this means $\tau(a+h)+s\tau(1)=\tau(a)+s\tau(1)$,
i.e. $\tau(a+h)=\tau(a)$. Now let $x=a+b$ and $y=h+k$ with $a,h\in R_h$, $b,k\in R_k$ and
$y\in I_\tau$. Then $h=\frac12(y+y^*)\in I_\tau$, and by (ii$'$)
$\tau(x+y)=\tau(a+h)=\tau(a)=\tau(x)$.

\emph{Step 4: the induced rank function} (cf. \cite[Theorem~I.1.17]{bib1}). By \eqref{eq17},
$\widetilde D(\pi(x)):=D_\tau(x)$ is a well-defined function on $R/I_\tau$. We show that
$\widetilde D\in F(R/I_\tau)$.
\begin{itemize}
\item[$(\alpha)$] \emph{Lower semicontinuity.} If $\pi(x_n)\to\pi(x)$, choose $w_n\in I_\tau$ with
$x_n+w_n\to x$. Then $\widetilde D(\pi(x))=D_\tau(x)\le\liminf_nD_\tau(x_n+w_n)=\liminf_n\widetilde D(\pi(x_n))$.
\item[$(\beta)$] \emph{Condition (iii)} follows from (iii) for $D_\tau$, since
$\pi(x)^*\pi(x)=\pi(x^*x)$, etc.
\item[$(\gamma)$] \emph{Condition (v).} If $\zeta,\eta,\zeta'\in R/I_\tau$, lift them to $z,y,z'\in R$;
by \eqref{eq14a}, $\widetilde D(\zeta\eta\zeta')=D_\tau(zyz')\le D_\tau(y)=\widetilde D(\eta)$.
Together with $(\alpha)$ this gives (v).
\item[$(\delta)$] \emph{Condition (iv).} Let $0\le\xi\le\eta$ in $R/I_\tau$ and $\varepsilon>0$; choose $a\ge0$ in $R$ with $\pi(a)=\xi$. By
Lemma~\ref{lemBH}, applied to the real C$^*$-algebra $R/I_\tau$ in place of $R$, there is $z$ with $z^*z=g_\varepsilon(\xi)$ and
$zz^*=zz^*\,g_{\varepsilon/8}(\eta)$. By $(\beta)$ and $(\gamma)$,
$\widetilde D(g_\varepsilon(\xi))=\widetilde D(zz^*)\le\widetilde D(g_{\varepsilon/8}(\eta))\le\widetilde D(\eta)$,
where in the last step we wrote $g_{\varepsilon/8}(\eta)=\eta\,k(\eta)$ with the continuous function
$k(t)=g_{\varepsilon/8}(t)/t$. Since $g_\varepsilon(\xi)=\pi(g_\varepsilon(a))$, we have
$\widetilde D(\xi)=D_\tau(a)=\sup_\varepsilon D_\tau(g_\varepsilon(a))=\sup_\varepsilon\widetilde D(g_\varepsilon(\xi))$.
Hence $\widetilde D(\xi)\le\widetilde D(\eta)$.
\item[$(\varepsilon)$] \emph{Condition (ii).} Let $\xi\perp\eta$ in $R/I_\tau$ and put
$c_1=\xi^*\xi$, $c_2=\eta^*\eta$. Then $(\xi+\eta)^*(\xi+\eta)=c_1+c_2$ and $c_1c_2=0$. Choose
$h\in R_h$ with $\pi(h)=c_1-c_2$; then $\pi(h_+)=c_1$, $\pi(h_-)=c_2$ and $h_+\perp h_-$, so by
$(\beta)$ and Theorem~\ref{thmrank}(a),
$\widetilde D(\xi+\eta)=D_\tau(h_++h_-)=D_\tau(h_+)+D_\tau(h_-)=\widetilde D(\xi)+\widetilde D(\eta)$.
\item[$(\zeta)$] \emph{Subadditivity} of $\widetilde D$ follows from \eqref{eq16}; in particular
$\widetilde D$ is weakly subadditive.
\end{itemize}

\emph{Step 5: assertion (c).} We may assume $\tau\ne0$; then $\tau(1)>0$ by Theorem~\ref{thmmon}, so
$1\notin I_\tau$ and $R/I_\tau$ is a nonzero unital real C$^*$-algebra (if $\tau=0$, then $I_\tau=R$ and all
assertions are trivial). By Step~4 and Theorem~\ref{thmrank}(c), there is a unique quasitrace
$\tau_1$ on $R/I_\tau$ with $D_{\tau_1}=\widetilde D$, namely
$\tau_1(\xi)=\int_0^\infty\widetilde D\big((\xi-t)_+\big)\,dt$ for $\xi\ge0$. For $a\in R_+$ this gives
$\tau_1(\pi(a))=\int_0^\infty D_\tau\big((a-t)_+\big)\,dt=\tau(a)$ by \eqref{eq11}. If $a\in R_h$,
then $\tau_1(\pi(a))+s\tau_1(1)=\tau_1(\pi(a+s1))=\tau(a+s1)=\tau(a)+s\tau(1)$ for $s=\|a\|$, and
$\tau_1(1)=\tau(1)$; hence $\tau_1(\pi(a))=\tau(a)$. Finally, for $x=a+b$ with $a\in R_h$,
$b\in R_k$, we get $\tau_1(\pi(x))=\tau_1(\pi(a))=\tau(a)=\tau(x)$. Thus $\tau=\tau_1\circ\pi$, and
$\tau_1$ is unique, since $\pi$ is surjective. It is faithful: if $\tau_1(\pi(x)^*\pi(x))=\tau(x^*x)=0$,
then $x\in I_\tau$, i.e. $\pi(x)=0$.

\smallskip
\noindent{Case 2 (via the complexification, for extendable $\tau$).}

\emph{Step 1.} By Lemma~\ref{lemextend}(a) there is a $2$-quasitrace $\sigma$ on $A$ with
$\sigma\circ\alpha=\sigma$ and $\sigma|_R=\tau$.

\emph{Step 2: the complex case.} By \cite[Proposition~3.2]{bib8} (which is based on \cite[Theorems~I.1.1 and II.2.2]{bib1}), the set
$I_\sigma=\{z\in A:\ \sigma(z^*z)=0\}$ is a closed two-sided ideal of $A$, and there is a
quasitrace $\sigma_1$ on $A/I_\sigma$ such that $\sigma=\sigma_1\circ\pi_A$, where
$\pi_A\colon A\to A/I_\sigma$ is the quotient map.

\emph{Step 3: restriction to $R$.} For $x\in R$ we have $\sigma(x^*x)=\tau(x^*x)$, hence
$I_\tau=I_\sigma\cap R$. Therefore $I_\tau$ is a closed two-sided ideal of $R$, and for
$x\in R$, $y\in I_\tau$,
\[
\tau(x+y)=\sigma(x+y)=\sigma_1\big(\pi_A(x)\big)=\sigma(x)=\tau(x),
\]
which gives the ideal part of (a) and (b) once more. The $*$-homomorphism from $R$ to
$A/I_\sigma$ given by $x\mapsto\pi_A(x)$ has kernel $I_\tau$, so it induces an injective
$*$-homomorphism $\iota\colon R/I_\tau\to A/I_\sigma$ with $\iota\circ\pi=\pi_A|_R$. Put
$\tau_1=\sigma_1\circ\iota$. Then $\tau_1\circ\pi=\sigma|_R=\tau$, so $\tau_1$ is real valued and satisfies (i$'$) and (ii$'$). If
$\widetilde C$ is a commutative $*$-subalgebra of $R/I_\tau$, then
$\iota(\widetilde C)+i\,\iota(\widetilde C)$ is a commutative $*$-subalgebra of $A/I_\sigma$, on
which $\sigma_1$ is linear; hence $\tau_1$ is linear on $\widetilde C$. Thus $\tau_1$ is a
quasitrace on $R/I_\tau$. Uniqueness and faithfulness of $\tau_1$ and the identity
$D_{\tau_1}\circ\pi=D_\tau$ follow exactly as at the end of Case~1, and (c) is proved. The construction is summarized in the
commutative diagram
\[
\begin{tikzpicture}[node distance=14mm and 26mm, >=stealth]
\node (R) {$R$};
\node (A) [right=of R] {$A=R+iR$};
\node (RI) [below=of R] {$R/I_\tau$};
\node (AI) [below=of A] {$A/I_\sigma$};
\node (C) at ($(RI)!0.5!(AI)+(0,-14mm)$) {$\mathbb R\subseteq\mathbb C$};
\draw[->] (R) -- node[above] {\small inclusion} (A);
\draw[->] (R) -- node[left] {$\pi$} (RI);
\draw[->] (A) -- node[right] {$\pi_A$} (AI);
\draw[->] (RI) -- node[above] {$\iota$} (AI);
\draw[->] (RI) -- node[below left] {$\tau_1$} (C);
\draw[->] (AI) -- node[below right] {$\sigma_1$} (C);
\end{tikzpicture}
\]
\end{proof}

\begin{remark}\label{remker}
Case~2 requires an extendable quasitrace because the canonical extension $\tilde\tau$ of
Lemma~\ref{lemext} is, in general, only a quasitrace on $A$, and there exist quasitraces on complex
C$^*$-algebras which are not $2$-quasitraces (Kirchberg, see \cite{bib11}). By Lemma~\ref{lemextend}, the
assumption holds for $4$-quasitraces, for traces, and for all $2$-quasitraces if $A$ is an
AW$^*$-algebra. Case~1 needs no such assumption.
\end{remark}

\section{Completeness and factorization through AW$^*$-algebras}

For a quasitrace $\rho$ on a unital real C$^*$-algebra $R$ put $\|x\|_{2,\rho}=\rho(x^*x)^{1/2}$ and
consider the condition
\[
\text{(Q)}\qquad \rho(a+b)^{1/2}\le\rho(a)^{1/2}+\rho(b)^{1/2}\qquad (a,b\in R_+).
\]
By Lemma~\ref{lemmet}(a) below, every $2$-quasitrace satisfies (Q). We formulate the following
results for quasitraces with property (Q) rather than for $2$-quasitraces, because the quasitrace
$\tau'$ constructed in Theorem~\ref{thmfact}(a) is only known to satisfy (Q).

\begin{lemma}\label{lemmet}
Let $\rho$ be a quasitrace on a unital real C$^*$-algebra $R$.
\begin{itemize}
\item[(a)] If $\rho$ is a $2$-quasitrace, then $\rho$ satisfies (Q).
\item[(b)] For all $x,y\in R$: $\|x^*\|_2=\|x\|_2$, $\|xy\|_2\le\|x\|\,\|y\|_2$ and
$\|xy\|_2\le\|x\|_2\,\|y\|$.
\item[(c)] If $\rho$ satisfies (Q), then for $x,y\in R$ and $a,b\in R_+$
\[
\|x+y\|_2^{2/3}\le\|x\|_2^{2/3}+\|y\|_2^{2/3},\qquad
\big|\rho(a)^{1/2}-\rho(b)^{1/2}\big|\le\rho(1)^{1/4}\,\|a-b\|_2^{1/2}.
\]
Consequently, $d_\rho(x,y)=\|x-y\|_2^{2/3}$ is a pseudometric on $R$ (a metric if $\rho$ is faithful),
the involution and the addition are $d_\rho$-continuous, $\rho$ is $d_\rho$-continuous on $R_+$, and
\begin{equation}\label{eqprod}
d_\rho(xy,x_0y_0)\le\|x\|^{2/3}d_\rho(y,y_0)+\|y_0\|^{2/3}d_\rho(x,x_0)\qquad(x,y,x_0,y_0\in R),
\end{equation}
so that the multiplication is jointly $d_\rho$-continuous on bounded sets.
\end{itemize}
\end{lemma}

\begin{proof}
(a) (cf. \cite[Lemma~3.5]{bib8}) Let $a,b\in R_+$ and $\lambda>0$, and put
$x=a^{1/2}\otimes e_{11}+b^{1/2}\otimes e_{21}$,
$x_\lambda=\lambda^{1/2}a^{1/2}\otimes e_{11}-\lambda^{-1/2}b^{1/2}\otimes e_{21}$ in $M_2(R)$. Then
$x^*x=(a+b)\otimes e_{11}$ and
\[
xx^*\le xx^*+x_\lambda x_\lambda^*=(1+\lambda)a\otimes e_{11}+(1+\lambda^{-1})b\otimes e_{22}.
\]
By Theorem~\ref{thmmon}, applied to the quasitrace $\rho_2$ on $M_2(R)$, by (i$'$), and by
Lemma~\ref{lembasic}(a),(b) (the two summands on the right commute, and
$\rho_2(b\otimes e_{22})=\rho_2(b\otimes e_{11})$),
\[
\rho(a+b)=\rho_2(x^*x)=\rho_2(xx^*)\le(1+\lambda)\rho(a)+(1+\lambda^{-1})\rho(b).
\]
If $\rho(a),\rho(b)>0$, the choice $\lambda=(\rho(b)/\rho(a))^{1/2}$ gives
$\rho(a+b)\le(\rho(a)^{1/2}+\rho(b)^{1/2})^2$; otherwise let $\lambda\to\infty$ or $\lambda\to0$.

(b) $\|x^*\|_2=\|x\|_2$ by (i$'$). Since $y^*x^*xy\le\|x\|^2y^*y$, Theorem~\ref{thmmon} gives
$\|xy\|_2\le\|x\|\,\|y\|_2$, and then $\|xy\|_2=\|y^*x^*\|_2\le\|y^*\|\,\|x^*\|_2=\|x\|_2\|y\|$.

(c) For $\lambda>0$,
$(x+y)^*(x+y)\le(x+y)^*(x+y)+(\lambda^{1/2}x-\lambda^{-1/2}y)^*(\lambda^{1/2}x-\lambda^{-1/2}y)
=(1+\lambda)x^*x+(1+\lambda^{-1})y^*y$, so by Theorem~\ref{thmmon} and (Q),
$\|x+y\|_2\le(1+\lambda)^{1/2}\|x\|_2+(1+\lambda^{-1})^{1/2}\|y\|_2$. For $\|x\|_2,\|y\|_2>0$ the choice
$\lambda=(\|y\|_2/\|x\|_2)^{2/3}$ gives $\|x+y\|_2\le(\|x\|_2^{2/3}+\|y\|_2^{2/3})^{3/2}$; the remaining
cases follow by letting $\lambda\to\infty$ or $\lambda\to0$. Next, $a\le b+|a-b|$, so by
Theorem~\ref{thmmon} and (Q), $\rho(a)^{1/2}\le\rho(b)^{1/2}+\rho(|a-b|)^{1/2}$, and by the
Cauchy--Schwarz inequality for the positive functional $\rho$ on $C^*(|a-b|,1)$,
$\rho(|a-b|)\le\rho(1)^{1/2}\rho(|a-b|^2)^{1/2}=\rho(1)^{1/2}\|a-b\|_2$; by symmetry we obtain the
second inequality. Finally, \eqref{eqprod} follows from the first inequality of (c) and from (b):
$\|xy-x_0y_0\|_2^{2/3}\le\|x(y-y_0)\|_2^{2/3}+\|(x-x_0)y_0\|_2^{2/3}$.
\end{proof}

The following theorem is a real analogue of \cite[Lemma~3.9]{bib8}; see also \cite[Theorem~3.3]{bib9}.

\begin{theorem}\label{thmcompl}
Let $\rho$ be a faithful quasitrace satisfying (Q) on a unital real C$^*$-algebra $R$ (for instance,
a faithful $2$-quasitrace). If the closed unit ball $R_1$ of $R$ is complete with respect to $d_\rho$,
then $R$ is a finite real AW$^*$-algebra and $\rho$ is normal, i.e.
$\rho\big(\sup_ip_i\big)=\sum_i\rho(p_i)$ for every orthogonal family $(p_i)$ of projections in $R$.
\end{theorem}

\begin{proof}
By Lemma~\ref{lemmet}, $d_\rho$ is a metric, and the involution, the addition and the multiplication
(on bounded sets) are $d_\rho$-continuous. In particular, if projections $q_n$ converge in $d_\rho$ to
$q\in R$, then $q=q^*=q^2$.

\emph{Step 1: $R$ is a Rickart $*$-ring.} Let $x\in R$, $a=x^*x$, $C=C^*(a,1)\cong C_{\mathbb R}(X)$
and $e_n=g_{1/n}(a)\in R_1$. By Lemma~\ref{lembasic}(a) and dominated convergence,
$\|e_m-e_n\|_2^2=\int_X\big(g_{1/m}(\hat a)-g_{1/n}(\hat a)\big)^2d\mu_C\to0$, $\|e_n^2-e_n\|_2\to0$
and $\|ae_n-a\|_2\to0$. Hence $(e_n)$ is $d_\rho$-Cauchy, and $e_n\to p$ for some $p\in R_1$. By
continuity, $p^*=p$, $p^2=\lim e_n^2=\lim e_n=p$, and $ap=\lim ae_n=a$. Thus
$(x-xp)^*(x-xp)=(1-p)a(1-p)=0$, i.e. $x=xp$. If $xy=0$, then $ay=0$, hence $g(a)y=0$ for every
continuous $g$ with $g(0)=0$, in particular $e_ny=0$, and $py=\lim e_ny=0$. Therefore the right
annihilator of $\{x\}$ is $(1-p)R$.

\emph{Step 2: orthogonal families of projections have suprema.} Let $(p_i)_{i\in I}$ be orthogonal
projections and $q_F=\sum_{i\in F}p_i$ for finite $F\subseteq I$. Since $\rho$ is linear on the
commutative algebra generated by the $p_i$, $\sum_{i\in F}\rho(p_i)=\rho(q_F)\le\rho(1)$, and for
$F\subseteq G$ we have $\|q_G-q_F\|_2^2=\rho(q_{G\setminus F})=\sum_{i\in G\setminus F}\rho(p_i)$. Choose finite
sets $F_1\subseteq F_2\subseteq\dots$ with $\sum_{i\notin F_k}\rho(p_i)<2^{-k}$. If $F\supseteq F_k$, then
$\|q_F-q_{F_k}\|_2^2<2^{-k}$, i.e. $d_\rho(q_F,q_{F_k})<2^{-k/3}$. In particular $(q_{F_k})$ is a
$d_\rho$-Cauchy sequence in $R_1$, so $q_{F_k}\to q$ for some $q\in R_1$, and for $F\supseteq F_k$ the
triangle inequality gives $d_\rho(q_F,q)\le2^{-k/3}+d_\rho(q_{F_k},q)$. Hence the whole net $(q_F)$ converges
to $q$. Then $q$ is a projection,
$qp_i=\lim_Fq_Fp_i=p_i$ for all $i$, and if $r$ is a projection with $rp_i=p_i$ for all $i$, then
$rq_F=q_F$ and hence $rq=q$. Thus $q=\sup_ip_i$, and by the continuity of $\rho$ on $R_+$,
$\rho(q)=\lim_F\rho(q_F)=\sum_i\rho(p_i)$.

\emph{Step 3.} A Rickart $*$-ring in which every orthogonal family of projections has a supremum is a
Baer $*$-ring \cite[\S4, Proposition~1]{bib5}. Hence $R$ is a real AW$^*$-algebra, and $\rho$ is normal by Step~2. If
$v^*v=1$, then $\rho(1-vv^*)=\rho(v^*v)-\rho(vv^*)=0$, so $vv^*=1$ since $\rho$ is faithful; thus $R$
is finite.
\end{proof}

\begin{theorem}\label{thmfact}
Let $\tau$ be a nonzero $2$-quasitrace on a unital real C$^*$-algebra $R$, and $A=R+iR$.
\begin{itemize}
\item[(a)] There exist a finite real AW$^*$-algebra $M$, a faithful normal quasitrace $\tau'$ on $M$
satisfying (Q), and a unital $*$-homomorphism $\theta\colon R\to M$ such that $\tau=\tau'\circ\theta$.
\item[(b)] The following conditions are equivalent:
\begin{itemize}
\item[(i)] $\tau$ is extendable;
\item[(ii)] there exist a finite real AW$^*$-algebra $M$ such that $M+iM$ is a finite AW$^*$-algebra, a
$2$-quasitrace $\tau'$ on $M$ and a unital $*$-homomorphism $\theta\colon R\to M$ with
$\tau=\tau'\circ\theta$.
\end{itemize}
In particular, (ii) holds for every $4$-quasitrace, for every trace, and for every $2$-quasitrace if
$A$ is an AW$^*$-algebra.
\end{itemize}
\end{theorem}

\begin{proof}
(a) Let $U$ be a free ultrafilter on $\mathbb N$, let $\ell^\infty(R)$ be the real C$^*$-algebra of
bounded sequences in $R$, and put $\bar\tau(X)=\lim_U\tau(x_n)$ for $X=(x_n)$; the limit exists since
$|\tau(x_n)|\le\tau(1)\|x_n\|$ (Theorem~\ref{thmmon}). If $B$ is a commutative $*$-subalgebra of
$\ell^\infty(R)$, then for every $n$ the $n$-th coordinates of the elements of $B$ form a commutative
$*$-subalgebra of $R$; hence $\bar\tau$ satisfies (i$'$)--(iii$'$). Since
$M_2(\ell^\infty(R))=\ell^\infty(M_2(R))$, $\bar\tau_2(X)=\lim_U\tau_2(x_n)$ is an extension of $\bar\tau$,
so $\bar\tau$ is a $2$-quasitrace. By Theorem~\ref{thmker},
$J=I_{\bar\tau}=\{X:\lim_U\tau(x_n^*x_n)=0\}$ is a closed two-sided ideal, and there is a faithful
quasitrace $\tau'$ on $M=\ell^\infty(R)/J$ with $\bar\tau=\tau'\circ\pi$, where $\pi$ is the quotient map.
In particular,
\begin{equation}\label{eqult}
\|\pi(X)\|_{2,\tau'}=\lim_U\|x_n\|_{2,\tau},\qquad d_{\tau'}(\pi(X),\pi(Y))=\lim_Ud_\tau(x_n,y_n).
\end{equation}

\emph{$\tau'$ satisfies (Q).} If $\xi,\eta\in M_+$, choose $X,Y\in\ell^\infty(R)_+$ with $\pi(X)=\xi$,
$\pi(Y)=\eta$ (lift self-adjoint elements and take positive parts). By Lemma~\ref{lemmet}(a) for
$\tau$, $\tau'(\xi+\eta)=\lim_U\tau(x_n+y_n)\le\lim_U\big(\tau(x_n)^{1/2}+\tau(y_n)^{1/2}\big)^2
=\big(\tau'(\xi)^{1/2}+\tau'(\eta)^{1/2}\big)^2$.

\emph{The unit ball $M_1$ is $d_{\tau'}$-complete} (cf. \cite[Lemma~4.1]{bib8}). Note first that
$\|\pi(Y)\|\le\lim_U\|y_n\|$ for $Y\in\ell^\infty(R)$: indeed, $J$ contains the ideal
$c_U=\{Z:\lim_U\|z_n\|=0\}$, and if $L=\lim_U\|y_n\|$ and $\varepsilon>0$, then $V=\{n:\|y_n\|<L+\varepsilon\}\in U$,
and the sequence $Z$ with $z_n=y_n$ for $n\notin V$, $z_n=0$ for $n\in V$ lies in $c_U$ and satisfies
$\|Y-Z\|\le L+\varepsilon$. Let $(\xi_k)$ be a $d_{\tau'}$-Cauchy sequence in $M_1$; passing to a
subsequence we may assume $d_{\tau'}(\xi_k,\xi_{k+1})<2^{-k}$. Choose $X^{(k)}=(x^{(k)}_n)_n$ with
$\pi(X^{(k)})=\xi_k$ and $\|X^{(k)}\|\le1+2^{-k}$. By \eqref{eqult}, the sets
\[
N_k=\{n\ge k:\ d_\tau(x^{(j)}_n,x^{(j+1)}_n)<2^{-j}\ \text{for } j=1,\dots,k\}
\]
belong to $U$; they decrease and $\bigcap_kN_k=\emptyset$. Put $y_n=x^{(k)}_n$ for
$n\in N_k\setminus N_{k+1}$ and $y_n=0$ for $n\notin N_1$, and $Y=(y_n)$. If $n\in N_k$, then
$n\in N_m\setminus N_{m+1}$ for some $m\ge k$, and the triangle inequality gives
$d_\tau(y_n,x^{(k)}_n)\le\sum_{j=k}^{m-1}2^{-j}<2^{1-k}$; moreover $\|y_n\|\le1+2^{-k}$. Hence, by
\eqref{eqult}, $d_{\tau'}(\pi(Y),\xi_k)\le2^{1-k}$ and $\|\pi(Y)\|\le\lim_U\|y_n\|\le1+2^{-k}$ for every
$k$. Thus $\pi(Y)\in M_1$ and $\xi_k\to\pi(Y)$; hence the original Cauchy sequence converges to
$\pi(Y)$ as well.

By Theorem~\ref{thmcompl}, applied to $M$ and $\tau'$, $M$ is a finite real AW$^*$-algebra and $\tau'$ is
normal. Finally, the map
$\theta(x)=\pi\big((x,x,\dots)\big)$ is a unital $*$-homomorphism, and $\tau'(\theta(x))=\tau(x)$.

(b) (i)$\Rightarrow$(ii). By Lemma~\ref{lemextend}(a) there is a $2$-quasitrace $\sigma$ on $A$ with
$\sigma\circ\alpha=\sigma$ and $\sigma|_R=\tau$. By \cite[Proposition~3.2]{bib8}, $I_\sigma$ is a closed ideal
and $\sigma$ induces a faithful quasitrace $\sigma_1$ on $A/I_\sigma$; since $\sigma\circ\alpha=\sigma$,
we have $\alpha(I_\sigma)=I_\sigma$, and $\alpha$ induces a $*$-anti-automorphism $\alpha_1$ of
$A/I_\sigma$ with $\sigma_1\circ\alpha_1=\sigma_1$. Let $(N,\sigma')$ be the AW$^*$-completion of
$(A/I_\sigma,\sigma_1)$ \cite[Definition~4.5]{bib8}: $N=\widetilde A/\widetilde I$, where $\widetilde A$ (resp.
$\widetilde I$) consists of the norm bounded sequences in $A/I_\sigma$ which are Cauchy (resp. tend to
$0$) in $d_{\sigma_1}$, and $\sigma'([(u_n)])=\lim_n\sigma_1(u_n)$; $N$ is a finite AW$^*$-algebra and
$\sigma'$ is a faithful normal quasitrace on $N$ \cite[\S4]{bib8}, which is a $2$-quasitrace by
\cite[Corollary~II.1.10]{bib1}. The map $\theta_A(z)=[(\pi_A(z))_n]$ is a unital $*$-homomorphism with
$\sigma=\sigma'\circ\theta_A$. Since
$\sigma_1(\alpha_1(w)^*\alpha_1(w))=\sigma_1(\alpha_1(ww^*))=\sigma_1(w^*w)$, $\alpha_1$ is isometric for
$d_{\sigma_1}$ and for the norm, so $\bar\alpha([(u_n)])=[(\alpha_1(u_n))]$ is a well-defined involutive
$*$-anti-automorphism of $N$ with $\bar\alpha\circ\theta_A=\theta_A\circ\alpha$. Put
$M=\{z\in N:\bar\alpha(z)=z^*\}$. By Lemma~\ref{lemform}, $M$ is a finite real AW$^*$-algebra with
$N=M+iM$. Since $\alpha(x)=x^*$ for $x\in R$, $\theta=\theta_A|_R$ maps $R$
into $M$. Let $\tau'=\mathrm{Re}\,\sigma'|_M$. If $a\in M_h$ and $b\in M_k$, then $a,-ib\in N_h$ and
$\sigma'(a+b)=\sigma'(a)+i\sigma'(-ib)$ with $\sigma'(a),\sigma'(-ib)\in\mathbb R$, so
$\tau'(a+b)=\sigma'(a)=\tau'(a)$. Conditions (i$'$) and (iii$'$) for $\tau'$ follow from (i) and (iii)
for $\sigma'$, since $B+iB$ is a commutative C$^*$-subalgebra of $N$ for every commutative real
C$^*$-subalgebra $B$ of $M$. Thus $\tau'$ is a quasitrace on $M$, and the same argument applied to the
extension $\sigma'_2$ of $\sigma'$ shows that $\mathrm{Re}\,\sigma'_2|_{M_2(M)}$ extends $\tau'$. Hence $\tau'$ is a $2$-quasitrace, and $\tau'\circ\theta=\mathrm{Re}\,\sigma|_R=\tau$.

(ii)$\Rightarrow$(i). Let $M$, $\tau'$, $\theta$ be as in (ii), and let $\sigma_M$ be the quasitrace on
$M+iM$ obtained from $\tau'$ by Lemma~\ref{lemext}. Since $M+iM$ is an AW$^*$-algebra, $\sigma_M$ is a
$2$-quasitrace \cite[Corollary~II.1.10]{bib1}. The complexification $\theta_c(x+iy)=\theta(x)+i\theta(y)$ is a
unital $*$-homomorphism $A\to M+iM$, so $\sigma=\sigma_M\circ\theta_c$ is a $2$-quasitrace on $A$, and
for $a\in R_h$ we have $\sigma(a)=\sigma_M(\theta(a))=\tau'(\theta(a))=\tau(a)$.

The last assertion follows from Lemma~\ref{lemextend}(b)--(d).
\end{proof}

\begin{proposition}\label{prop2n}
In the situation of Theorem~\ref{thmfact}(a), if $\tau$ is a $2n$-quasitrace for some $n\in\mathbb N$,
then $\tau'$ is an $n$-quasitrace on $M$. In particular, if $\tau$ is a $4$-quasitrace, then $\tau'$ is
a $2$-quasitrace.
\end{proposition}

\begin{proof}
Let $\tau_{2n}$ be a quasitrace on $M_{2n}(R)=M_2(M_n(R))$ with $\tau_{2n}(x\otimes e_{11})=\tau(x)$,
and put $\tau_n(X)=\tau_{2n}(X\otimes e_{11})$ for $X\in M_n(R)$. Then $\tau_n$ is a $2$-quasitrace on
$M_n(R)$ (with extension $\tau_{2n}$) and $\tau_n(x\otimes e_{11})=\tau(x)$. On
$\ell^\infty(M_n(R))=M_n(\ell^\infty(R))$ put $\bar\tau_n(X)=\lim_U\tau_n(X_k)$, with the same
free ultrafilter $U$ as in the proof of Theorem~\ref{thmfact}(a). Exactly as for $\bar\tau$
in the proof of Theorem~\ref{thmfact}(a), $\bar\tau_n$ is a $2$-quasitrace, and
$\bar\tau_n(X\otimes e_{11})=\bar\tau(X)$ for $X\in\ell^\infty(R)$. By Theorem~\ref{thmker},
$I=I_{\bar\tau_n}$ is a closed two-sided ideal of $M_n(\ell^\infty(R))$, and $\bar\tau_n=\rho\circ\pi_I$
for a quasitrace $\rho$ on $M_n(\ell^\infty(R))/I$, where $\pi_I$ is the quotient map.

We claim that $M_n(J)\subseteq I$, where $J=I_{\bar\tau}$. Indeed, for $y\in J$ we have
$(y\otimes e_{ij})^*(y\otimes e_{ij})=y^*y\otimes e_{jj}$, and by Lemma~\ref{lembasic}(b) (with a
permutation unitary) $\bar\tau_n(y^*y\otimes e_{jj})=\bar\tau_n(y^*y\otimes e_{11})=\bar\tau(y^*y)=0$.
So $y\otimes e_{ij}\in I$, and since $I$ is an ideal, $M_n(J)\subseteq I$. Consequently, there is a
surjective unital $*$-homomorphism $q\colon M_n(M)=M_n(\ell^\infty(R))/M_n(J)\to M_n(\ell^\infty(R))/I$
with $q\circ(\pi\otimes\mathrm{id}_n)=\pi_I$. Since a surjective $*$-homomorphism maps commutative real
C$^*$-subalgebras onto commutative real C$^*$-subalgebras, $\tau'_n=\rho\circ q$ is a quasitrace on
$M_n(M)$, and for $X\in\ell^\infty(R)$
\[
\tau'_n\big(\pi(X)\otimes e_{11}\big)=\bar\tau_n(X\otimes e_{11})=\bar\tau(X)=\tau'\big(\pi(X)\big).
\]
Hence $\tau'$ is an $n$-quasitrace.
\end{proof}

\begin{corollary}\label{corprop}
Let $\tau$ be a quasitrace on a unital real C$^*$-algebra $R$. Then:
\begin{enumerate}
\item $\tau$ is order-preserving on $R_h$;
\item $|\tau(x)-\tau(y)|\le\tau(1)\|x-y\|$ for all $x,y\in R$; in particular $\tau$ is continuous;
\item $|\tau(x)|\le\tau(1)\|x\|$ for all $x\in R$; in particular $\tau$ is bounded;
\item if $\tau$ is extendable (e.g. a $4$-quasitrace, a trace, or a $2$-quasitrace on $R$ with
$R+iR$ an AW$^*$-algebra), then $\tau$ is an $n$-quasitrace for every $n\in\mathbb N$.
\end{enumerate}
\end{corollary}

\begin{proof}
Items 1--3 are Theorem~\ref{thmmon} (for 3 take $y=0$). For 4, let $\sigma$ be a $2$-quasitrace on
$A$ which coincides with $\tau$ on $R_h$. By \cite[Proposition~II.4.1]{bib1}, every $2$-quasitrace on a
C$^*$-algebra is an $n$-quasitrace for every $n$; hence $\sigma$ is an $n$-quasitrace. Since
$\tau(a+b)=\tau(a)=\sigma(a)$ for $a\in R_h$, $b\in R_k$, Proposition~\ref{proprestr} shows that $\tau$
is an $n$-quasitrace.

Alternatively, let $M$, $\tau'$, $\theta$ be as in Theorem~\ref{thmfact}(b)(ii). By
Theorem~\ref{thmphiT} and Corollary~\ref{cornq}, $\tau'$ is an $n$-quasitrace with an extension
$\tau'_n$ to $M_n(M)$, and $\tau'_n\circ(\theta\otimes\mathrm{id}_n)$ is a quasitrace on $M_n(R)$
extending $\tau$.
\end{proof}

As a further consequence we obtain a partial real analogue of Haagerup's theorem \cite{bib8} (partial, because it
concerns extendable quasitraces only; the restriction is removed in Corollary~\ref{corallext}(c)
modulo \cite{bib13}). We call a real
C$^*$-algebra \emph{exact} if its complexification is exact; by \cite[Theorem~11.8]{bib16} this agrees with the
intrinsic notion of exactness for real operator systems.

\begin{corollary}\label{corexact}
Let $R$ be a unital real C$^*$-algebra such that $A=R+iR$ is exact. Then every extendable quasitrace
on $R$ is a trace. In particular, every $4$-quasitrace on $R$ is a trace.
\end{corollary}

\begin{proof}
If $\tau$ is extendable, let $\sigma$ be as in Lemma~\ref{lemextend}(a). By \cite[Theorem~5.11]{bib8} (every
$2$-quasitrace on a unital exact C$^*$-algebra is a trace), $\sigma$ is linear, hence so is
$\tau=\sigma|_R$.
\end{proof}

\begin{remark}\label{remRR}
In \cite{bib18} it is stated that for every $n$-quasitrace $\tau$ on a real C$^*$-algebra $R$ the natural
extension $\tau_c(x+iy)=\tau(x)+i\tau(y)$ is an $n$-quasitrace on $R+iR$, and a real analogue of
Haagerup's theorem is deduced from this. As explained in Remark~\ref{remopen1}, we do not know whether
$\tau_c$ satisfies condition (i) of Definition~\ref{defq} for a nonlinear $\tau$, i.e.\ whether
$\tau(c^*c+d^*d)=\tau(cc^*+dd^*)$ for all $c,d\in R$; this is why we work with the extension of
Lemma~\ref{lemext} and with the notion of extendability instead. Corollary~\ref{corallext} below
recovers the conclusion of \cite{bib18} for all $2$-quasitraces, modulo the results of \cite{bib13}.
\end{remark}

\begin{remark}\label{remconv}
From now on, for a unital real C$^*$-algebra $R$ we write $q(R)$ for the set of normalized
$2$-quasitraces on $R$, and $T(R)$ for the set of normalized traces on $R$; by
Lemma~\ref{lemextend}(c) and Corollary~\ref{corprop}, $T(R)\subseteq q(R)$.
\end{remark}

\begin{corollary}\label{corq}
Let $R$ be a unital real C$^*$-algebra. Then $q(R)$ is a compact convex set in the topology of
pointwise convergence, and $T(R)$ is a closed convex subset of $q(R)$.
\end{corollary}

\begin{proof}
If $\tau\in q(R)$ with extension $\tau_2$, then $\tau_2(1)=2$, so $|\tau(x)|\le\|x\|$ and
$|\tau_2(X)|\le2\|X\|$ by Theorem~\ref{thmmon}. Conditions (i$'$)--(iii$'$), the normalization and the
relation $\tau_2(x\otimes e_{11})=\tau(x)$ are preserved under convex combinations of pairs
$(\tau,\tau_2)$ and under pointwise limits. By Tychonoff's theorem the set of such pairs is compact in
$\prod_{x\in R}[-\|x\|,\|x\|]\times\prod_{X\in M_2(R)}[-2\|X\|,2\|X\|]$, and $q(R)$ is its image under
the continuous projection onto the first factor. Linearity is preserved under pointwise limits and
convex combinations, so $T(R)$ is closed and convex.
\end{proof}

\subsection{Consequences of recent results on finite real AW$^*$-algebras}\label{sec:A}

Following \cite[Definition~7.1]{bib13}, a real AW$^*$-algebra $B$ is called \emph{semi-abelian} if every projection
of $B$ is central (over the reals this does not mean commutativity: the quaternions $\mathbb H$ are
semi-abelian). We use the following results of the recent preprint \cite{bib13}; since \cite{bib13} has not yet
been refereed, we state them as hypotheses (A1)--(A3) and indicate explicitly which of the results
below depend on them.
\begin{itemize}
\item[(A1)] {\rm \cite[Lemma~7.11, Theorem~7.4]{bib13}} Every real AW$^*$-algebra $M$ has a largest central projection
$z$ such that $zM$ is semi-abelian, and the complexification of $(1-z)M$ is an AW$^*$-algebra. The second
assertion combines Handelman's theorem \cite[Corollary~3.12]{bib14} (matrix rings over a real AW$^*$-algebra
without nonzero central semi-abelian (in \cite{bib14}: abelian) projections are real AW$^*$-algebras) with
\cite[Proposition~7.3]{bib13} ($M_2(R)$ is a real AW$^*$-algebra if and only if $R+iR$ is an AW$^*$-algebra; here
$R+iR$ is identified, via the map $\varphi$ of Lemma~\ref{lemext}, with the fixed-point algebra of
$\mathrm{Ad}\,J$, $J=1\otimes(e_{21}-e_{12})$, in $M_2(R)$).
\item[(A2)] {\rm \cite[Lemma~7.29(ii)]{bib13}} Every quasitrace on a semi-abelian real AW$^*$-algebra is a trace.
\item[(A3)] {\rm \cite[Theorems~7.30 and 7.31]{bib13}} Every quasitrace on a finite real AW$^*$-algebra $M$ is of the
form $\phi\circ T_M$, where $T_M\colon M\to Z(M)_h$ is the center-valued quasitrace and $\phi$ is a positive
linear functional, and it is an $n$-quasitrace for every $n$.
\end{itemize}
In particular, (A3) removes the assumption ``$A$ is a finite AW$^*$-algebra'' from Theorem~\ref{thmphiT} and
Corollary~\ref{cornq} and extends them to $1$-quasitraces; this also shows that the quasitrace
$\tau'$ of Theorem~\ref{thmfact}(a) is always a $2$-quasitrace (without (A3), Proposition~\ref{prop2n}
gives this only for $4$-quasitraces $\tau$). The statement (A2) has a short proof, which we include: if $B$ is semi-abelian, then $B_h=Z(B)_h$ (approximate
$a\in B_h$ by linear combinations of its spectral projections, Lemma~\ref{lemspec}), so a quasitrace $\tau$ on
$B$ satisfies $\tau(x)=\tau(\mathrm{Re}\,x)$ with $\mathrm{Re}\,x\in Z(B)_h$; hence $\tau$ is linear, and
$\mathrm{Re}(xy)=\mathrm{Re}(yx)$ \cite[(7.1)]{bib13} shows that it is tracial.

\begin{theorem}\label{thmallext}
Assume {\rm(A1)} and {\rm(A3)}. Then every $2$-quasitrace $\tau$ on a unital real C$^*$-algebra $R$ is
extendable.
\end{theorem}

\begin{proof}
We may assume $\tau\neq0$. By Theorem~\ref{thmfact}(a), $\tau=\tau'\circ\theta$, where $M$ is a finite real
AW$^*$-algebra, $\tau'$ is a quasitrace on $M$ and $\theta\colon R\to M$ is a unital $*$-homomorphism. By
(A3), $\tau'$ is a $2$-quasitrace. Let $z$ be as in (A1), and put $M_0=zM$, $M_1=(1-z)M$; these are real
AW$^*$-algebras with units $z$ and $1-z$, and $M=M_0\oplus M_1$, $M+iM=(M_0+iM_0)\oplus(M_1+iM_1)$.

Let $\tau_j$ be the restriction of $\tau'$ to $M_j$ $(j=0,1)$. Since $M_2(M_j)$ is the corner of $M_2(M)$
cut out by the central projection $z_j\otimes1$ $(z_0=z,\ z_1=1-z)$, the restriction of an extension $\tau'_2$
of $\tau'$ to $M_2(M_j)$ extends $\tau_j$; thus $\tau_j$ is a $2$-quasitrace on $M_j$. By (A2) (proved above), $\tau_0$ is a trace, and Lemma~\ref{lemextend}(c)
gives a $2$-quasitrace $\sigma_0$ on $M_0+iM_0$ with $\sigma_0=\tau_0$ on $(M_0)_h$. By (A1), $M_1+iM_1$ is an
AW$^*$-algebra, and Lemma~\ref{lemextend}(d) gives a $2$-quasitrace $\sigma_1$ on $M_1+iM_1$ with
$\sigma_1=\tau_1$ on $(M_1)_h$.

Put $\sigma_M(w_0+w_1)=\sigma_0(w_0)+\sigma_1(w_1)$ for $w_j\in M_j+iM_j$. Conditions (i), (ii) of
Definition~\ref{defq} are clear, and if $B$ is a commutative C$^*$-subalgebra of $M+iM$, then its images under
the central compressions $w\mapsto z_jw$ are commutative, so $\sigma_M$ is linear on $B$. The same argument for
the direct sum of the extensions of $\sigma_0$ and $\sigma_1$ to $2\times2$ matrices shows that $\sigma_M$ is a
$2$-quasitrace. If $a\in M_h$, then $za$ and $(1-z)a$ are commuting self-adjoint elements with sum $a$, so
$\tau'(a)=\tau_0(za)+\tau_1((1-z)a)=\sigma_M(a)$. Finally, exactly as in the proof of
Theorem~\ref{thmfact}(b), (ii)$\Rightarrow$(i), $\sigma=\sigma_M\circ\theta_c$ is a $2$-quasitrace on
$A=R+iR$ with $\sigma(a)=\tau'(\theta(a))=\tau(a)$ for $a\in R_h$.
\end{proof}

\begin{corollary}\label{corallext}
Assume {\rm(A1)} and {\rm(A3)}, and let $\tau$ be a $2$-quasitrace on a unital real C$^*$-algebra $R$. Then:
\begin{itemize}
\item[(a)] $\tau$ is an $n$-quasitrace for every $n\in\mathbb N$;
\item[(b)] $\tau$ factors through a finite real AW$^*$-algebra $M$ such that $M+iM$ is a finite
AW$^*$-algebra, as in Theorem~\ref{thmfact}(b)(ii);
\item[(c)] if $R+iR$ is exact, then $\tau$ is a trace.
\end{itemize}
\end{corollary}

\begin{proof}
By Theorem~\ref{thmallext}, $\tau$ is extendable; now apply Corollary~\ref{corprop}(4),
Theorem~\ref{thmfact}(b) and Corollary~\ref{corexact}, respectively.
\end{proof}

\section*{Declaration of generative AI and AI-assisted technologies in the manuscript preparation process}

During the preparation of this work the authors used Claude Fable 5.1 (Anthropic) and ChatGPT 6
(OpenAI) as auxiliary tools: to obtain suggestions for the proofs of some theorems and lemmas, and to
check arguments, references and the \LaTeX{} typesetting. Every suggestion was verified line by line
by the authors; it was accepted only after the authors had checked its correctness themselves, and
otherwise it was corrected, rewritten or discarded. All proofs in their final form have been checked
by the authors, who take full responsibility for the content of the article.

\end{document}